\documentclass[12pt]{article}

\usepackage[a4paper,margin=3cm]{geometry}

\usepackage{amsmath,amssymb,amsthm,mathrsfs}
\usepackage{mathtools}
\usepackage{bm}
\usepackage{dsfont}
\usepackage{bbm}

\usepackage{booktabs}
\usepackage{enumitem}
\usepackage{microtype}
\usepackage[affil-it]{authblk}

\usepackage{graphicx}
\graphicspath{{Figures/}}
\usepackage{xcolor}
\usepackage[
 colorlinks=true,
 linkcolor=blue!55!black,
 citecolor=blue!55!black,
 urlcolor=blue!55!black
]{hyperref}

\numberwithin{equation}{section}

\theoremstyle{plain}
\newtheorem{theorem}{Theorem}[section]
\newtheorem{lemma}[theorem]{Lemma}
\newtheorem{proposition}[theorem]{Proposition}
\newtheorem{corollary}[theorem]{Corollary}

\theoremstyle{definition}
\newtheorem{definition}[theorem]{Definition}

\newtheorem{condition}[theorem]{Condition}

\theoremstyle{remark}
\newtheorem{remark}[theorem]{Remark}

\newcommand{\diff}{\,\mathrm{d}}

\begin{document}

\title{\textbf{Ridge regularization for\\[2pt] spherical functional autoregressions}}

\author[ ]{Claudio Durastanti\thanks{Corresponding author. E-mail: \texttt{claudio.durastanti@uniroma1.it}}}
\author[ ]{Anna Vidotto\thanks{E-mail: \texttt{anna.vidotto@uniroma1.it}}}
\affil[ ]{Department of Basic and Applied Sciences for Engineering, Sapienza University of Rome}

\date{18 December 2026}

\maketitle

\begin{abstract}
We study ridge-regularized estimation for spherical functional autoregressive
(SPHAR) models with Gaussian isotropic innovations within each harmonic degree; independence across degrees is required only for the joint results (functional central limit theorems and lower bound). Exploiting the harmonic diagonalization induced by isotropy,
we introduce an estimator with degree-dependent penalty and establish, via Stein--Malliavin calculus,
quantitative Gaussian approximations in Wasserstein distance for the normalized ridge score and, under explicit remainder and bias conditions, asymptotic normality of the estimator. We also prove a central limit theorem for finitely many
weighted linear functionals of the truncated operator estimator, including pointwise evaluation
of the reconstructed kernel, on a scale depending on the ratio between sample size and truncation level. With spectral truncation and a suitable ridge scaling, the estimator attains the minimax-optimal Hilbert--Schmidt rate over
Sobolev-type operator classes, and, under independence across degrees, an Assouad-type lower bound shows that the rate cannot be improved. The ridge estimator is the
posterior mean under a conjugate Gaussian prior for the conditional likelihood, which gives a
marginal-likelihood criterion for data-driven selection of the penalty; its adaptivity
is explored numerically only. Numerical experiments illustrate the rates and the Gaussian approximations, the bias--variance trade-off in the penalty, the empirical-Bayes selector, and the role of Gaussianity within each degree.
\end{abstract}

\vspace{-0.5em}
\begin{center}
\begin{minipage}{0.88\textwidth}\small
\noindent\textbf{Keywords:} spherical functional autoregressions; ridge regularization; spherical harmonics; Stein--Malliavin calculus; Wasserstein distance; minimax estimation; empirical Bayes.\\[3pt]
\noindent\textbf{MSC 2020:} 62M10; 62R10; 62J07; 62C20; 60F05; 60G60.
\end{minipage}
\end{center}
\vspace{1em}

\section{Introduction}\label{sec:intro}

%\paragraph{Motivation.}
Random fields observed over the sphere across time arise in climate science and geophysics, where quantities such as global surface temperature, pressure, precipitation and sea-surface temperature are recorded as gridded fields at successive times, and in cosmology, where the temperature and polarization maps of the Cosmic Microwave Background are analyzed as realizations of isotropic random fields. Since the spatial domain is the sphere $\mathbb{S}^2$, any sensible model must respect its geometry. Functional autoregressive (FAR) models, by treating each time snapshot as a single infinite-dimensional observation, offer a natural and parsimonious framework for capturing both the spatial dependence within each field and the temporal dynamics across fields.

%\paragraph{Functional autoregressions and the spherical setting.}
FAR processes in abstract Hilbert spaces have been studied extensively,
starting from the monograph~\cite{bosq2000}, which remains the
standard reference for linear processes in function spaces (see also
\cite{aue2015prediction,horvathkokoszka2012,kokoszka2017introduction} for
more recent contributions on prediction and inference for functional time
series, and \cite{brockwell1991timeseries} for the classical time-series
background). The spherical setting offers a key simplification through
isotropy: an isotropic linear operator on $L^2(\mathbb{S}^2)$ is diagonal
in the spherical harmonic basis, reducing the infinite-dimensional regression
to a collection of separate finite-dimensional autoregressions indexed by
the harmonic degree $\ell\geq 0$. Each such regression inherits a natural
multiplicity: the eigenspace at degree $\ell$ has dimension $2\ell+1$, so
the $2\ell+1$ independent modes provide replicated scalar observations of the
same dynamics. The effective sample size at degree $\ell$ is therefore
$N(2\ell+1)$, where $N$ is the number of observed time points. Spherical autoregressive models in the present sense, for fields on $\mathbb S^2$, should not be confused with autoregressive models for time series taking values on a sphere, as in~\cite{zhu2024sphericalAR}.

%\paragraph{The SPHAR framework and OLS estimation.}
The spherical functional autoregressive (SPHAR) framework was introduced and
analyzed in depth by~\cite{cm21}. For the OLS kernel estimator with truncation
$L_N\sim N^d$, their paper establishes: (i) consistency in $L^2$ and $L^\infty$ norms, with an
optimal truncation rate determined by the kernel regularity; (ii) a quantitative central limit theorem in Wasserstein distance
for multi-point kernel evaluations, normalized by $\sqrt{N/L_N}$ and
requiring undersmoothing, with rate $O(N^{-1/2}+N^{-d_*}\log N)$, where $d_*>0$ depends on the regularity of the kernels, so that the rate approaches $N^{-1/2}$ for smooth kernels, proved
via the Stein--Malliavin calculus (see~\cite{nourdinpeccati2012}); and (iii) weak convergence
of the kernel estimator as a process in the space $C_p[-1,1]$ of continuous $\mathbb R^p$-valued functions, under stronger (finite
support) regularity conditions. The present paper builds directly on this framework; our
contribution is to replace OLS with ridge regularization and to develop the
resulting minimax theory and Bayesian interpretation, neither of which is
addressed in~\cite{cm21}.

%\paragraph{Regularized estimation: $\ell^1$ and ridge.}
The paper~\cite{cdv21} addressed the operator
reconstruction problem through $\ell^1$ regularization. Their theory rests on oracle inequalities for the LASSO and is
naturally suited to operators that are sparse in the harmonic domain; their
simulations also show gains over least squares for moderately non-sparse
kernels, while least squares remains competitive in the highly non-sparse case.
The present paper pursues a complementary direction: dense autoregressive operators whose coefficients decay smoothly across harmonic degrees, as is natural when the angular power spectrum decreases according to a power law. In this regime ridge regularization is a natural tool: it stabilizes the degree-wise regressions without enforcing sparsity, and it preserves the uniform treatment of all harmonic modes within each degree.

Ridge regularization has a long history in classical regression and inverse
problems (see, among others, \cite{engl96,hastie2020ridge,hastie2009esl}); it has been studied for concurrent functional
regression in~\cite{manrique2018ridge}, for large VAR models in~\cite{ballarin2025ridge} (see~\cite{basu2015} for $\ell_1$-regularized estimation of sparse VAR models)
and for Bayesian VAR inference in~\cite{ghosh2019bayesianVAR}.
In the spherical isotropic setting, the geometry of the eigenspaces suggests the degree-dependent penalty
$\tau_\ell = \lambda_N(2\ell+1)/(4\pi)$,
which scales with the multiplicity of each degree and emerges naturally both from the effective-sample-size
interpretation and from a conjugate Gaussian prior (Section~\ref{sec:bayesian_interpretation}).

%\paragraph{Statistical challenge: uniform control across harmonic degrees.}
The main difficulty in moving from the per-degree to the operator level is
that the stochastic and approximation errors must be controlled uniformly over
an increasing number of degrees, which are more numerous and less energetic at high frequencies.
Combining ridge regularization with spectral truncation maps the problem onto a diagonal
Gaussian sequence model (see for instance \cite{pinsker80,cavalier08,tsybakov09}), with Sobolev-type
classes of isotropic operators as the natural regularity classes.

%\paragraph{Main contributions.}
In this paper we develop a theory of ridge-regularized
estimation for SPHAR models. Working throughout with isotropic operators
and their harmonic diagonalization, and with innovations that are Gaussian and isotropic degree by degree, we make the following contributions.

\begin{enumerate}[label=(\roman*)]
\item \emph{Degree-dependent ridge estimator.}
We introduce and analyze a ridge estimator with degree-dependent
penalty $\tau_\ell = \lambda_N(2\ell+1)/(4\pi)$ and establish
non-asymptotic mean-squared-error bounds at each harmonic degree.
These bounds make explicit the role of the effective sample size
$N(2\ell+1)$ and of the ridge scale relative to the design matrix; when the ridge scale is bounded below they hold for every sample size (Proposition~\ref{prop:ridge_small_sample}).
Three qualitatively distinct regularization regimes -- negligible, critical,
and dominant -- are identified and their contributions to the bias--variance
trade-off are separated.

\item \emph{Quantitative Gaussian approximation.}
We establish a quantitative central limit theorem in the Wasserstein distance for the
normalized ridge score, with rate $O\bigl((N(2\ell+1))^{-1/2}\bigr)$, where
$N(2\ell+1)$ is the effective sample size at degree $\ell$. The result transfers to the ridge
estimator itself whenever the linearization remainder and the ridge bias are negligible
(Theorem~\ref{thm:ridge_fixed_degree_clt}); the Gaussian approximation of the score also holds for degrees growing with $N$ (Proposition~\ref{prop:ridge_quantitative_clt} and Remark~\ref{rem:ridge_growing_degree}). The proof follows the
Nourdin--Peccati Stein--Malliavin strategy of~\cite{cm21,nourdinpeccati2012}, with cumulant bounds for the ridge score obtained through an explicit
quadratic-form representation, a new small-ball argument controlling the inverse of the regularized design in place of
inverse-Wishart moments, which do not apply to lagged designs, and the multivariate
Nourdin--Peccati--R\'eveillac bound of~\cite{nourdinpeccatireveillac2010} for the full coefficient vector, since the Cram\'er--Wold device does not preserve Wasserstein rates.

\item \emph{Functional central limit theorem.}
For the truncated estimator, we prove (Theorem~\ref{thm:functional_clt}) a quantitative joint Gaussian
approximation of finitely many weighted linear functionals of the estimation error on the scale
$\sqrt{N/L_N}$, with the ridge bias centered explicitly, and deduce a pointwise kernel CLT with
explicit variance $1/(8\pi^3\sqrt{1-z^2})$ at $z\in(-1,1)$
(Corollary~\ref{cor:pointwise_kernel_clt}), when the innovations are independent across degrees, that is, a Gaussian spherical white noise.

\item \emph{Minimax-optimal operator estimation.}
Combining degree-wise ridge estimation with spectral truncation at level
$L_N \asymp N^{1/(2s+1)}$, we derive Hilbert--Schmidt risk bounds
and show (Theorem~\ref{thm:upper_bound})
that the ridge estimator with oracle truncation level achieves the rate
$N^{-2s/(2s+1)}$ over Sobolev-type classes $\mathcal{F}_s(\eta)$ of isotropic
operators, provided the nominal ridge scale $r^\circ_{\ell,N}$ of Section~\ref{subsec:oracle_truncation}, discounted by the Sobolev weight, satisfies $\max_{\ell<L_N}r^\circ_{\ell,N}(1+\ell)^{-s}=O(N^{-s/(2s+1)})$. We translate this condition into an admissible
penalty $\lambda_N$, which can stay fixed for a range of spectral decays,
and point out that the result shows that ridge does not worsen the rate rather than that it improves it.
A matching lower bound via an Assouad-type argument (see \cite{tsybakov09}; Theorem~\ref{thm:functional_minimax_lower_bound})
shows that the rate is intrinsic to the estimation problem and cannot be improved uniformly over $\mathcal{F}_s(\eta)$ by any estimator.

\item \emph{Bayesian interpretation and empirical Bayes selection.}
We show that the ridge estimator with penalty $\tau_\ell$ coincides with
the posterior mean under a natural conjugate Gaussian prior, with respect to the
conditional likelihood of the autoregression. This provides a principled
interpretation of the degree-dependent penalty. Building on it, we derive an
explicit marginal-likelihood (evidence) criterion for data-driven selection of
$\lambda_N$, a one-dimensional optimization; its adaptive properties are not
analyzed and are only illustrated numerically. See
also~\cite{durastanti26} for related spectral Bayesian regression on the
sphere.

\item \emph{Numerical experiments.}
Simulations illustrate the effective-sample-size scaling, the Hilbert--Schmidt rates, the Gaussian limit and variance of the pointwise
kernel estimator, the empirical-Bayes selector, and the finite-sample behavior of ridge relative to least squares and to $\ell_1$ regularization.
\end{enumerate}

%\paragraph{Comparison with prior work.}
Relative to~\cite{cm21}, from which the harmonic decomposition, the
effective-sample-size insight and the Stein--Malliavin strategy are taken, the
novelty lies in items (i)--(vi) above:
ridge instead of OLS, a new treatment of the regularized lagged design and of the score cumulants, a functional CLT, and
a Hilbert--Schmidt/Sobolev minimax analysis not pursued there (for minimax rates in functional linear regression, see~\cite{hall07}). We also provide a Bayesian interpretation and explore the resulting
empirical-Bayes penalty selector numerically.
For least squares, pointwise asymptotic normality is in~\cite{cm21}; our result covers ridge, allows a bounded ridge scale
and, in its general form (Theorem~\ref{thm:functional_clt}), involves no growth restriction linking $L_N$ to $N$, whereas the pointwise
statement, as in~\cite{cm21}, needs undersmoothing. Relative
to~\cite{cdv21}, we study ridge under Sobolev decay, which yields explicit
rates and distributional limits, whereas their analysis rests on LASSO oracle
inequalities; the two sets of results are complementary and not directly
comparable.

%\paragraph{Limitations.}
We work throughout with isotropic SPHAR operators, which have a diagonal
representation in the spherical harmonic basis. The case of non-isotropic
autoregressive operators, where off-diagonal interactions between harmonic
degrees are present, requires a substantially different approach and is left
to future work. The innovations need only be Gaussian and isotropic degree by degree: independence across degrees, which makes them the Gaussian spherical white noise of~\cite{cm21}, is used for the functional limit theorems, including their explicit covariance, and for the lower bound. Gaussianity within each degree, on the contrary, cannot be dropped without new arguments: for isotropic but non-Gaussian innovations the $2\ell+1$ modes of a degree are uncorrelated but need not be independent, and the design matrix and the score may then concentrate at the rate $N^{-1/2}$ only, which degrades the remainder bounds and the Wasserstein rates (Remark~\ref{rem:A1bis}). Likewise, a full frequentist theory of the empirical Bayes
selector, including uniform risk bounds over Sobolev classes, is beyond the
scope of this paper; the minimax-optimality results of Section~\ref{sec:risk_minimax}
are stated for a prescribed smoothness index $s$. The central limit theorem for the reconstructed kernel is centered at the ridge bias,
which is unknown; confidence intervals follow only under undersmoothing, where ridge is asymptotically equivalent to least squares.
Finally, the benefits of ridge over least squares at small effective sample sizes are quantified here only qualitatively and observed numerically.

\paragraph{Plan of the paper.}
Section~\ref{sec:harm} introduces the spherical harmonic framework, isotropic
operators and the SPHAR model; Section~\ref{sec:ridge_regression} develops the per-degree ridge estimator and
its probabilistic analysis; Section~\ref{sec:functional_clt} lifts these results to the functional level
(spectral truncation, Sobolev regularity, bias--variance decomposition, regularization regimes, functional central limit theorem);
Section~\ref{sec:risk_minimax} derives Hilbert--Schmidt risk bounds and proves minimax optimality, with a matching lower bound;
Section~\ref{sec:bayesian_interpretation} gives the Bayesian interpretation and the empirical-Bayes selection of the penalty;
Section~\ref{sec:numerical} presents the numerical experiments.

\section{Harmonic Representation of Spherical Functional Autoregressions}
\label{sec:harm}

This section fixes the framework used throughout the paper and contains no new results. We recall that isotropic Hilbert--Schmidt operators (see~\cite{wei12}) on
$L^2(\mathbb S^2)$ are diagonal in the spherical harmonic basis and are therefore identified with their spectral coefficients (Section~\ref{subsec:harmonic_representation}), and we introduce the spherical functional autoregressive (SPHAR) model,
whose dynamics decouple across harmonic degrees into scalar autoregressions with $2\ell+1$ modes sharing the same coefficients (Section~\ref{subsec:sphar}).
Harmonic analysis on the sphere is classical (see~\cite{mp11,sze59,vmk88}), with isotropic random fields and their spatio--temporal extensions in~\cite{ls15,porcu2016spatio};
functional autoregressions in abstract Hilbert spaces go back to~\cite{bosq2000}, and the SPHAR model is the one introduced in~\cite{cm21} and developed from an $\ell_1$-regularization perspective in~\cite{cdv21}.

%------------------------------------------------------------
\subsection{Harmonic representation and isotropic operators}
\label{subsec:harmonic_representation}

The family of real spherical harmonics
\[
\{Y_{\ell,m}:\ell\geq0,\;-\ell\leq m\leq\ell\},
\]
obtained from the classical complex harmonics by suitable real linear
combinations (see \cite{mp11,vmk88}), forms a complete orthonormal basis of
$L^2(\mathbb{S}^2)$. Thus,
\[
\int_{\mathbb{S}^2}
Y_{\ell,m}(x)Y_{\ell',m'}(x)\,\diff x
=
\delta_{\ell}^{\ell'}\delta_m^{m'}.
\]
For a square-integrable random field
$T:\mathbb{S}^2\times\Omega\to\mathbb{R}$, we write
\[
T(x)
=
\sum_{\ell=0}^{\infty}\sum_{m=-\ell}^{\ell}
a_{\ell,m}Y_{\ell,m}(x),
\qquad
a_{\ell,m}
=
\langle T,Y_{\ell,m}\rangle_{L^2(\mathbb{S}^2)},
\]
where the expansion converges in
$L^2(\Omega\times\mathbb{S}^2)$ (see, e.g., \cite{ls15,mp11}).
The index $\ell$ determines the angular resolution, while for each fixed
$\ell$ the index $m$ ranges over the $2\ell+1$ modes associated with that
degree.

The addition formula
\[
\sum_{m=-\ell}^{\ell}
Y_{\ell,m}(x)Y_{\ell,m}(y)
=
\frac{2\ell+1}{4\pi}P_\ell(x\cdot y),
\]
where $P_\ell$ is the Legendre polynomial of degree $\ell$, shows that the
projection onto the harmonic subspace of degree $\ell$ has a rotationally
invariant kernel (see \cite{mp11,sze59}).

In particular, an isotropic operator $\Phi$ acts diagonally on the spherical
harmonic basis:
\[
\Phi Y_{\ell,m}
=
\varphi_\ell Y_{\ell,m},
\qquad
\ell\geq0,\quad -\ell\leq m\leq\ell.
\]
Thus, $\Phi$ is completely characterized by the sequence of spectral
coefficients $\{\varphi_\ell\}_{\ell\geq0}$ and, in the harmonic basis, has the
block-diagonal representation
\[
\Phi
=
\operatorname{diag}
\bigl(\varphi_\ell I_{2\ell+1}:\ell\geq0\bigr).
\]
For Hilbert--Schmidt operators,
\[
\|\Phi\|_{\mathrm{HS}}^2
=
\sum_{\ell=0}^{\infty}
(2\ell+1)\varphi_\ell^2.
\]
The corresponding integral kernel, whenever represented in $L^2$,
has the zonal form
\[
K(x,y)
=
\sum_{\ell=0}^{\infty}
\frac{2\ell+1}{4\pi}
\varphi_\ell P_\ell(x\cdot y).
\]

%------------------------------------------------------------
\subsection{Spherical functional autoregressive models}
\label{subsec:sphar}

Let $\{T_t:t\in\mathbb{Z}\}$ be a sequence of random elements in
$L^2(\mathbb{S}^2)$. Following \cite{cm21}, a spherical functional
autoregressive process of order $p$, denoted by SPHAR$(p)$, is defined by
\begin{equation}
\label{eq:spharp}
T_t(x)
=
\sum_{j=1}^p (\Phi_jT_{t-j})(x)
+
Z_t(x),
\qquad x\in\mathbb{S}^2,
\end{equation}
where $\Phi_1,\ldots,\Phi_p$ are isotropic Hilbert--Schmidt operators and
$\{Z_t:t\in\mathbb{Z}\}$ is a sequence of zero-mean innovation fields.
This model is a spherical, isotropically structured subclass of functional
autoregressions in Hilbert spaces; see \cite{bosq2000,cm21}.

By Section~\ref{subsec:harmonic_representation}, each autoregressive operator is $\Phi_j=\operatorname{diag}\bigl(\varphi_{\ell,j}I_{2\ell+1}:\ell\geq0\bigr)$, with spectral coefficients $\varphi_{\ell,j}$.
Expanding \eqref{eq:spharp} in spherical harmonics gives
\begin{equation}
\label{eqn:recursion}
a_{\ell,m}(t)
=
\sum_{j=1}^p
\varphi_{\ell,j}a_{\ell,m}(t-j)
+
a_{\ell,m;Z}(t),
\qquad
\ell\geq0,\quad -\ell\leq m\leq\ell.
\end{equation}
Thus, for each fixed harmonic degree $\ell$, the $2\ell+1$ coefficients
indexed by $m$ follow identical scalar AR$(p)$ dynamics.

For each $\ell\ge0$ we write $\mathbf a_{\ell;Z}(t)=(a_{\ell,m;Z}(t))_{-\ell\le m\le\ell}$ for the harmonic block of degree $\ell$ of the innovation $Z_t$. Following~\cite{cm21}, we call the innovation sequence a spherical white noise, in the following sense.

\begin{definition}[Spherical white noise]
\label{def:white_noise}
Let $\{Z_t:t\in\mathbb Z\}$ be random fields on $\mathbb S^2$, independent and identically distributed over $t$, centered, with finite variance $\mathbb E\|Z_t\|^2_{L^2(\mathbb S^2)}<\infty$.
\begin{enumerate}[label=(\alph*)]
\item $\{Z_t\}$ has \emph{Gaussian isotropic harmonic blocks} if, for every $\ell\ge0$, the coefficients $a_{\ell,m;Z}(t)$, $-\ell\le m\le\ell$, are independent $\mathcal N(0,C_{\ell;Z})$ variables.
\item $\{Z_t\}$ is a \emph{Gaussian spherical white noise}~\cite[Definition~3]{cm21} if each $Z_t$ is a Gaussian isotropic field; equivalently, (a) holds and the blocks $\mathbf a_{\ell;Z}(t)$ of different degrees $\ell$ are independent.
\end{enumerate}
\end{definition}

The equivalence in (b) holds because the coefficients of a Gaussian field are jointly Gaussian, and uncorrelated by isotropy (see~\cite{bm07}), hence independent; conversely, independent $\mathcal N(0,C_{\ell;Z})$ coefficients define a Gaussian field whose law is invariant under rotations, which act on each block through orthogonal matrices. In (a) each block is isotropic, but no assumption is made on the joint law of different blocks.

We assume throughout that the innovations have Gaussian isotropic harmonic blocks, so that in particular
\begin{equation}
\label{eqn:ClZ}
\mathbb{E}\!\left[
a_{\ell,m;Z}(t)
a_{\ell,m';Z}(t')
\right]
=
\delta_t^{t'}\delta_m^{m'}C_{\ell;Z},
\end{equation}
where $\{C_{\ell;Z}\}_{\ell\geq0}$ is the angular power spectrum of the
innovation field. Nothing is assumed on the dependence between blocks of different degrees, except where they are taken independent, so that the innovations are a Gaussian spherical white noise: in the functional limit theorems of Section~\ref{subsec:joint_functional_clt} and in the lower bound of Section~\ref{subsec:minimax_optimality}. Blocks that are correlated across degrees are allowed, but then $Z_t$ is not isotropic, since isotropy makes the harmonic coefficients uncorrelated~\cite{bm07}. We assume
\[
C_{\ell;Z}>0,
\qquad
\ell\geq0,
\]
which ensures identifiability of the autoregressive coefficients at every
harmonic degree.

For each $\ell\geq0$, define the autoregressive polynomial
\[
p_\ell(z)
=
1-\sum_{j=1}^p\varphi_{\ell,j}z^j.
\]
We assume that there exists $\delta>0$ such that
\begin{equation}
\label{eq:stability}
p_\ell(z)\neq0
\qquad\text{for all } |z|\leq1+\delta,\quad \ell\geq0.
\end{equation}
This uniform stability condition provides the uniform control of the temporal
autoregressions required below and, for a summable innovation spectrum
(see Section~\ref{sec:ridge_regression}), a stationary causal solution of
\eqref{eq:spharp} in $L^2(\mathbb S^2)$; see \cite{cm21}.

For a truncation level $L_N$, interpreted as the total number of harmonic
degrees retained in the estimator, we consider
\[
\ell=0,\ldots,L_N-1.
\]
The corresponding truncated autoregressive operators are defined by
\begin{equation}
\label{eq:operator_truncation}
\Phi_j^{(L_N)}
=
\operatorname{diag}
\bigl(
\varphi_{\ell,j}I_{2\ell+1}:
0\leq\ell\leq L_N-1
\bigr),
\qquad
j=1,\ldots,p.
\end{equation}
Their estimators will consequently take the form
\begin{equation}
\label{eq:operator_estimator}
\widehat{\Phi}_j^{(L_N)}
=
\operatorname{diag}
\bigl(
\widehat{\varphi}_{\ell,j}I_{2\ell+1}:
0\leq\ell\leq L_N-1
\bigr),
\qquad
j=1,\ldots,p.
\end{equation}
The distinction between the full operators $\Phi_j$, their truncated versions
$\Phi_j^{(L_N)}$, and the estimators $\widehat{\Phi}_j^{(L_N)}$ will be
maintained throughout.

\section{Estimation of spherical functional autoregressions via harmonic decomposition}
\label{sec:ridge_regression}

This section develops and analyzes a ridge-regularized estimator of the autoregressive operators
$\Phi_j:L^2(\mathbb S^2)\to L^2(\mathbb S^2)$, $j=1,\ldots,p$, of the SPHAR model of Section~\ref{sec:harm}.
Isotropy reduces their estimation to a collection of finite-dimensional regressions indexed by the harmonic degree, one per $\ell$,
each with effective sample size $N(2\ell+1)$. In Section~\ref{subsec:per_degree_regression} we define the per-degree ridge
estimator with penalty proportional to $2\ell+1$ and its effective ridge scale. In Section~\ref{subsec:auxiliary_results} we prove moment bounds for the
normalized design and score, an inverse-moment bound for the regularized lagged design obtained through a small-ball argument,
the mean-square bound and the stochastic linearization of the estimator, and a bound valid at every sample size when the ridge scale is bounded below.
In Section~\ref{subsec:ridge_clt} we establish a fixed-degree central limit theorem and a Wasserstein bound, with rate $(N(2\ell+1))^{-1/2}$,
for the normalized score at a growing degree, together with its vector version; the transfer to the estimator holds under explicit remainder and bias conditions.
Spectral approaches to spherical autoregressions were introduced in~\cite{cm21}, whose Stein--Malliavin strategy (see~\cite{nourdinpeccati2012,nourdinpeccatireveillac2010}) we follow, and developed for
$\ell_1$-regularization in~\cite{cdv21}; see also~\cite{aue2015prediction} for spectral methods in functional prediction.
The new ingredient is the control of the regularized lagged design, for which the inverse-Wishart formula of~\cite{matsumoto12} does not apply.
Ridge regularization is classical in regression and inverse problems (see~\cite{engl96,hastie2020ridge,hastie2009esl})
and has been used for large vector autoregressions in~\cite{ballarin2025ridge}; sparse VAR models are estimated by $\ell_1$-regularization in~\cite{basu2015}.

The truncation level $L_N$, and the distinction between full operators, truncated operators and estimators, are as in Section~\ref{subsec:sphar}.

\subsection{Per-degree regression and ridge estimator}
\label{subsec:per_degree_regression}

Recall the SPHAR$(p)$ model \eqref{eq:spharp} and the harmonic recursion \eqref{eqn:recursion}: for each fixed degree $\ell$, the $2\ell+1$ coefficients follow
identical scalar AR$(p)$ dynamics.

For $\ell\geq0$ and $m=-\ell,\ldots,\ell$, let $X_{\ell,m;N}$ be the $N\times p$ matrix with entries $[X_{\ell,m;N}]_{t,i}=a_{\ell,m}(p+t-i)$, $t=1,\ldots,N$, $i=1,\ldots,p$. Let
\[
\boldsymbol{\phi}_{\ell}
=
(\varphi_{\ell,1},\ldots,\varphi_{\ell,p})^\prime
\]
and let $\boldsymbol{\varepsilon}_{\ell,m;N}$ denote the corresponding vector
of innovation coefficients. Then \eqref{eqn:recursion} can be written, for
each $m$, as a linear regression with $N$ temporal observations.

The regression uses the observations $a_{\ell,m}(1),\ldots,a_{\ell,m}(N+p)$:
the response of the $t$-th regression equation is $a_{\ell,m}(t)$,
$t=p+1,\ldots,N+p$, and its regressors are $a_{\ell,m}(t-1),\ldots,a_{\ell,m}(t-p)$.
Let $Y_{\ell,m;N}=(a_{\ell,m}(p+1),\ldots,a_{\ell,m}(N+p))^{\prime}\in\mathbb R^N$
and let $Y_{\ell;N}\in\mathbb R^{N(2\ell+1)}$,
$X_{\ell;N}\in\mathbb R^{N(2\ell+1)\times p}$ and $\boldsymbol{\varepsilon}_{\ell;N}$ be obtained by stacking
$Y_{\ell,m;N}$, $X_{\ell,m;N}$ and $\boldsymbol{\varepsilon}_{\ell,m;N}$ over $m=-\ell,\ldots,\ell$; the effective sample size at degree $\ell$ is $N(2\ell+1)$, and
\begin{equation}
Y_{\ell;N}=X_{\ell;N}\boldsymbol{\phi}_\ell+\boldsymbol{\varepsilon}_{\ell;N}.
\end{equation}
Throughout, the observations are taken from the stationary solution of \eqref{eq:spharp}; a different initialization would add transient terms, which we do not track.
Given a penalty $\tau_\ell=\tau_\ell^{(N)}\ge0$, the \emph{ridge estimator} at
degree $\ell$ is
\begin{equation}
\label{eq:ridge_definition}
\widehat{\boldsymbol{\phi}}_{\ell;N}^{\mathrm{ridge}}
=
\operatorname*{arg\,min}_{\boldsymbol\phi\in\mathbb R^p}
\Bigl\{\|Y_{\ell;N}-X_{\ell;N}\boldsymbol\phi\|^2+\tau_\ell\|\boldsymbol\phi\|^2\Bigr\}
=
\bigl(X_{\ell;N}^{\prime}X_{\ell;N}+\tau_\ell I_p\bigr)^{-1}
X_{\ell;N}^{\prime}Y_{\ell;N},
\end{equation}
which reduces to the least-squares estimator of~\cite{cm21} when
$\tau_\ell=0$ (for $\tau_\ell=0$ the inverse exists almost surely when $N(2\ell+1)\ge p$, and has finite fourth moment
whenever $N(2\ell+1)\ge M_0(p)$, by Lemma~\ref{lem:inverse_moment} below).

%------------------------------------------------------------
The per-degree analysis below is based on conditions analogous to those
adopted in~\cite{cm21,cdv21}. They ensure the non-degeneracy of the
harmonic regressions and the uniform control of the covariance matrices needed
for the ridge estimator, and are stated in the form used in the subsequent proofs.

For each $\ell$, let $C_\ell(k)$ denote the autocovariance at lag $k$ of the stationary solution of the scalar recursion \eqref{eqn:recursion} at degree $\ell$, which exists under \textbf{(A2)} below, and let $C_\ell=C_\ell(0)$ be its variance; let
\[
\rho_\ell(k)
=
\frac{C_\ell(k)}{C_\ell}
\]
be the corresponding autocorrelation function, and define the $p\times p$
autocorrelation matrix
\[
\Sigma_\ell
=
\bigl(\rho_\ell(i-j)\bigr)_{1\leq i,j\leq p}.
\]

\begin{condition}[Conditions on the stochastic process]\label{cond:A1A3}
We impose the following conditions on the innovation fields and the
autoregressive process.
\begin{itemize}
\item \textbf{(A1)} The innovation fields $\{Z_t:t\in\mathbb{Z}\}$ have Gaussian isotropic harmonic blocks in the sense of Definition~\ref{def:white_noise}(a): independent
and identically distributed over time and centered, with, for every $\ell\ge0$, independent $\mathcal N(0,C_{\ell;Z})$ coefficients of degree $\ell$, that is \eqref{eqn:ClZ}, and $C_{\ell;Z}>0$. No assumption is made on the dependence between different degrees.
\item \textbf{(A1bis)} The harmonic blocks $(a_{\ell,m;Z}(t))_{m,t}$ of different degrees $\ell$ are independent. Together with \textbf{(A1)}, this means that $\{Z_t\}$ is a Gaussian spherical white noise in the sense of~\cite[Definition~3]{cm21}, that is, each $Z_t$ is a Gaussian isotropic field. Where it is needed is explained in Remark~\ref{rem:A1bis} and each time it is invoked; ranges such as \textbf{(A1)}--\textbf{(A5)} never include \textbf{(A1bis)}.
\item \textbf{(A2)} The autoregressive polynomials $p_\ell$ are uniformly stable, that is, \eqref{eq:stability} holds for some $\delta>0$.
\item \textbf{(A3)} The correlation spectral density
\[
f_\ell(\lambda)
=
\frac{1}{2\pi}
\sum_{k=-\infty}^{\infty}
\rho_\ell(k)e^{\mathrm{i}k\lambda},
\qquad
\lambda\in[-\pi,\pi],
\]
is continuous and strictly positive for every $\ell$. Moreover, its minimum
is uniformly bounded away from zero:
\[
\inf_{\ell\geq0}\;
\inf_{\lambda\in[-\pi,\pi]}
f_\ell(\lambda)>0.
\]
\end{itemize}
\end{condition}

Under \textbf{(A3)}, the matrices $\Sigma_\ell$ are positive
definite. In particular, the spectral bounds for Toeplitz covariance matrices
give
\[
2\pi\min_\lambda f_\ell(\lambda)
\leq
\lambda_{\min}(\Sigma_\ell)
\leq
\lambda_{\max}(\Sigma_\ell)
\leq
2\pi\max_\lambda f_\ell(\lambda).
\]
Consequently, there exists a constant $c>0$, independent of $\ell$, such that
\[
\lambda_{\min}(\Sigma_\ell)\geq c,
\qquad
\|\Sigma_\ell^{-1}\|_{\mathrm{op}}\leq c^{-1},
\qquad
\ell\geq0.
\]

\begin{remark}[On the conditions \textbf{(A1)}--\textbf{(A3)}]
\label{rem:conditions}
For the AR$(p)$ dynamics, $C_\ell$ and $C_{\ell;Z}$ are linked by
$C_{\ell;Z}/C_\ell=1-\sum_{j=1}^p\varphi_{\ell,j}\rho_\ell(j)
=2\pi\bigl(\int_{-\pi}^{\pi}|p_\ell(e^{\mathrm i\lambda})|^{-2}\diff\lambda\bigr)^{-1}$.
Under \textbf{(A2)} and $\sup_\ell\max_j|\varphi_{\ell,j}|<\infty$ (which follows
from the Hilbert--Schmidt property of the operators), $p_\ell$ is bounded above
and below on the unit circle, uniformly in $\ell$, so that
\begin{equation}
\label{eq:CZ_over_C_bounds}
0<c_Z\le \frac{C_{\ell;Z}}{C_\ell}\le C_Z^{+}<\infty
\qquad\text{for all }\ell\ge0 .
\end{equation}
In particular \textbf{(A3)} is a consequence of \textbf{(A1)}--\textbf{(A2)}; we keep it
as a separate item because it is the form in which the lower bound on $\lambda_{\min}(\Sigma_\ell)$ is used
below. Moreover, $C_\ell$ and $C_{\ell;Z}$ determine each other through the previous identity, so that the two spectra cannot be chosen
independently.
\end{remark}

\begin{remark}[Role of \textbf{(A1)} and \textbf{(A1bis)}]
\label{rem:A1bis}
Condition \textbf{(A1)} only constrains the law of the innovations degree by degree, and this is all that the per-degree analysis needs: the regression at degree $\ell$ involves only the coefficients $a_{\ell,m}(t)$ of that degree, so that the moment bounds, the inverse moments of the design and the Gaussian approximations of Section~\ref{sec:ridge_regression} depend on the law of a single block. The same holds when the errors of different degrees are only added up through expectations, as in the Hilbert--Schmidt risk bounds and in the upper bound of Section~\ref{sec:risk_minimax}, because the expectation of a sum does not see the covariance between its terms.

Independence across degrees, \textbf{(A1bis)}, is a different kind of requirement. It becomes necessary when the estimation errors of different degrees are combined into one random variable whose distribution, and not only whose mean, is studied, as in the functional central limit theorems of Section~\ref{subsec:joint_functional_clt}. There the covariance of the leading term is the sum of the per-degree covariances only if the scores of different degrees are uncorrelated, and its fourth cumulant is the sum of the per-degree cumulants if they are independent. These two facts give the explicit covariance $\Gamma_N$ and, for the pointwise kernel estimator, the explicit variance. We also invoke \textbf{(A1bis)} in the lower bound, where independence makes the observations of the other degrees uninformative about the sign to be detected at a given degree. Without \textbf{(A1bis)} a different phenomenon appears: if, for instance, $\varepsilon_{\ell,m}(t)=C_{\ell;Z}^{1/2}\chi_m(t)$ for all $\ell\ge|m|$, with independent standard Gaussian $\chi_m(t)$, the variance of the linear part of the functional statistics of Section~\ref{subsec:joint_functional_clt} depends on the weights $g$: it is of order $L_N$ for $g\equiv1$ and tends to zero for the weights of pointwise kernel evaluation, so that in either case the scale $\sqrt{N/L_N}$ is no longer the right one, and a joint estimator could exploit the dependence between degrees, so that we claim no lower bound for a fixed dependent innovation law.

Gaussianity within each degree, on the contrary, cannot be dropped without new arguments. Consider innovations that are isotropic, with independent blocks of different degrees, whose degree-$\ell$ block is $\bigl((2\ell+1)C_{\ell;Z}W_t\bigr)^{1/2}u_t$, where $u_t$ is uniform on the unit sphere of $\mathbb R^{2\ell+1}$ and $W_t\ge0$ is independent of $u_t$, with mean one and variance $v>0$. Each block is isotropic with covariance $C_{\ell;Z}I_{2\ell+1}$, but its coefficients are uncorrelated and not independent; this is unavoidable, since by~\cite{bm07} independence of the coefficients of an isotropic field forces it to be Gaussian. For $p=1$ and $\varphi_{\ell,1}=0$ the design entry $d_{\ell;N}(1,1)$ has variance $v/N$, instead of the order $1/(N(2\ell+1))$ of \eqref{eq:design_entry_variance}, and the fourth cumulant of the normalized score does not decay with $\ell$ either (Section~\ref{subsec:num_gaussianity} and Figure~\ref{fig:nongaussian}). The leading variance of the estimator is unaffected, since it depends on second moments only, but the bounds \eqref{eq:design_entry_variance}--\eqref{eq:score_cumulant_bound} and the remainder of Lemma~\ref{lem:ridge_linearization} degrade: our arguments would give the rate $N^{-1/2}$ in Section~\ref{sec:ridge_regression}, instead of $(N(2\ell+1))^{-1/2}$, and a remainder of order $\sqrt{L_N/N}$ in Section~\ref{subsec:joint_functional_clt}, which requires $L_N=o(N)$. Gaussianity is used in Isserlis' formula and the cumulants of Gaussian quadratic forms (Lemma~\ref{lem:ridge_moments}), in the small-ball and Hanson--Wright arguments (Lemma~\ref{lem:inverse_moment}) and in the Stein--Malliavin bounds; a non-Gaussian theory would need conditions on the fourth-order cumulants of the innovations, an anti-concentration condition and different tools for quantitative central limit theorems, which we do not pursue here.
\end{remark}

\begin{condition}[Condition on the ridge penalty]
\label{cond:A4}
\textbf{(A4)} The ridge parameters $\tau_\ell=\tau_\ell^{(N)}$, $\ell=0,\ldots,L_N-1$, are non-negative.
\end{condition}

The ridge parameter may depend on both the harmonic degree and the sample size, and (A4) imposes no asymptotic regime on it. Each result below states
the regime it needs as a condition on the effective ridge scale $r_{\ell,N}$ defined below, which compares $\tau_\ell^{(N)}$ with the effective sample size $N(2\ell+1)$ at degree $\ell$.

\begin{condition}[Condition on the angular power spectrum]
\label{cond:A5}
\textbf{(A5)} The field has finite variance: $C_\ell>0$ for every $\ell\ge0$ and $\sum_{\ell\ge0}(2\ell+1)C_\ell<\infty$.
\end{condition}

Condition \textbf{(A5)} is not an additional assumption: it follows from \textbf{(A1)}--\textbf{(A2)}. By \textbf{(A2)}, the recursion \eqref{eqn:recursion} at degree $\ell$ has a stationary solution, whose variance satisfies $C_\ell\ge C_{\ell;Z}>0$ because the innovation is uncorrelated with the past, and by \eqref{eq:CZ_over_C_bounds}
$\sum_\ell(2\ell+1)C_\ell\le c_Z^{-1}\sum_\ell(2\ell+1)C_{\ell;Z}=c_Z^{-1}\,\mathbb E\|Z_t\|^2_{L^2(\mathbb S^2)}<\infty$; hence \eqref{eq:spharp} has a stationary causal solution in $L^2(\mathbb S^2)$, see \cite{cm21}. We state it separately because it is the form in which the angular power spectrum of the field enters below. No rate of decay is imposed, and the power-law spectra assumed in~\cite{cm21,cdv21} are covered. The estimation results below use $C_\ell$ only through the
ratios in \eqref{eq:CZ_over_C_bounds} and through the normalization of the ridge penalty,
which involves the factor $C_\ell^{-1}$. A leading example is the polynomial decay
$C_\ell=c_\alpha\ell^{-\alpha}$ for $\ell\ge1$, with $c_\alpha>0$ and $\alpha>2$ (and $C_0>0$), which satisfies
\textbf{(A5)}; it is used only in Remarks~\ref{rem:ridge_bias_clt} and~\ref{rem:admissible_lambda}. For this example,
combining \textbf{(A4)} and the definition of $C_\ell$ gives, for $\ell\geq1$,
\[
\frac{\tau_\ell^{(N)}}{C_\ell N(2\ell+1)}
=
\frac{\tau_\ell^{(N)}\ell^\alpha}
{c_\alpha N(2\ell+1)}.
\]
Introduce the normalized matrices
\begin{equation}
D_{\ell;N}
=
\frac{1}{C_\ell N(2\ell+1)}
\left(
X_{\ell;N}^{\prime}X_{\ell;N}
+
\tau_\ell^{(N)} I_p
\right)
\end{equation}
and
\begin{equation}
U_{\ell;N}
=
\frac{1}{C_\ell\sqrt{N(2\ell+1)}}
X_{\ell;N}^{\prime}
\boldsymbol{\varepsilon}_{\ell;N}.
\end{equation}
With this notation,
\begin{equation}
\label{eq:ridge_normalized}
\sqrt{N(2\ell+1)}
\left(
\widehat{\boldsymbol{\phi}}_{\ell;N}^{\mathrm{ridge}}
-
\boldsymbol{\phi}_\ell
\right)
=
D_{\ell;N}^{-1}
\left(
U_{\ell;N}
-
\frac{\tau_\ell^{(N)}}
{C_\ell\sqrt{N(2\ell+1)}}
\boldsymbol{\phi}_\ell
\right).
\end{equation}

The corresponding population matrix is
\begin{equation}
\Sigma_\ell^{\tau,N}
=
\Sigma_\ell
+
\frac{\tau_\ell^{(N)}}
{C_\ell N(2\ell+1)}I_p,
\end{equation}
where
\begin{equation}
r_{\ell,N}=\frac{\tau_\ell^{(N)}}{C_\ell N(2\ell+1)}
\end{equation}
is the \emph{effective ridge scale}, so that $\Sigma_\ell^{\tau,N}=\Sigma_\ell+r_{\ell,N}I_p$,
and therefore
\[
\mathbb{E}[D_{\ell;N}]
=
\Sigma_\ell^{\tau,N}.
\]

It is useful to introduce
\[
R_{\ell;N}
=
U_{\ell;N}
-
\frac{\tau_\ell^{(N)}}
{C_\ell\sqrt{N(2\ell+1)}}
\boldsymbol{\phi}_\ell.
\]
Then \eqref{eq:ridge_normalized} can be written as
\[
\sqrt{N(2\ell+1)}
\left(
\widehat{\boldsymbol{\phi}}_{\ell;N}^{\mathrm{ridge}}
-
\boldsymbol{\phi}_\ell
\right)
=
D_{\ell;N}^{-1}R_{\ell;N}.
\]
Adding and subtracting
$(\Sigma_\ell^{\tau,N})^{-1}R_{\ell;N}$ gives the decomposition
\begin{align}
\sqrt{N(2\ell+1)}
\left(
\widehat{\boldsymbol{\phi}}_{\ell;N}^{\mathrm{ridge}}
-
\boldsymbol{\phi}_\ell
\right)
&=
(\Sigma_\ell^{\tau,N})^{-1}R_{\ell;N}
\nonumber\\
&\quad+
\left[
D_{\ell;N}^{-1}
-
(\Sigma_\ell^{\tau,N})^{-1}
\right]
R_{\ell;N}.
\label{eq:ridge_decomposition}
\end{align}

The first term contains both the leading stochastic score and the deterministic
ridge bias, while the second term is the stochastic error arising from
replacing the population matrix by its empirical counterpart. The dependence
of both terms on $\tau_\ell^{(N)}$ will be kept explicit in the results below.

%-----------------------------------------
\subsection{Auxiliary results for the ridge estimator}
\label{subsec:auxiliary_results}

We next establish the moment bounds and stochastic approximation results needed for the asymptotic analysis. Throughout this subsection $p$ is fixed, and constants $C$, $C_1$, $C_2,\ldots$ may change from line to line but are independent of $\ell$, $N$ and $\tau_\ell^{(N)}$.

We first establish the two basic moment estimates that will be repeatedly
used below.

\begin{lemma}[Moment bounds for the normalized design and score]
\label{lem:ridge_moments}

Assume \textbf{(A1)}--\textbf{(A2)}. There exists a constant $C>0$ such that, for every $\ell\geq0$ and $N>p$,
\begin{equation}
\label{eq:design_entry_variance}
\mathbb{E}
\left[
d_{\ell;N}(i,j)
-
\mathbb{E}d_{\ell;N}(i,j)
\right]^2
\leq
\frac{C}{N(2\ell+1)},
\qquad
i,j=1,\ldots,p,
\end{equation}
where $d_{\ell;N}(i,j)$ denotes the $(i,j)$-th entry of $D_{\ell;N}$.

Moreover, let
\[
S_{\ell}^{\tau,N}
=
(\Sigma_\ell^{\tau,N})^{-1}
\]
and set
\[
\widetilde U_{\ell;N}^{\tau}
=
S_{\ell}^{\tau,N}U_{\ell;N}.
\]
Then, for every deterministic vector $c\in\mathbb R^p$,
\begin{equation}
\label{eq:score_cumulant_bound}
\operatorname{Cum}_4
\left[
c^{\prime}U_{\ell;N}
\right]
\leq
\frac{C\|c\|^4}{N(2\ell+1)}.
\end{equation}
In particular, since $\|S_\ell^{\tau,N}\|_{\mathrm{op}}\le\|\Sigma_\ell^{-1}\|_{\mathrm{op}}\le C$,
\begin{equation}
\label{eq:score_cumulant_tilde}
\operatorname{Cum}_4
\left[
v^{\prime}\widetilde U_{\ell;N}^{\tau}
\right]
\leq
\frac{C\|v\|^4}{N(2\ell+1)}
\qquad\text{for all }v\in\mathbb R^p,
\end{equation}
uniformly in $\ell$, in $N$ and in the ridge parameter $\tau_\ell^{(N)}\ge0$.
\end{lemma}

\begin{proof}
We first consider the entries of the normalized design matrix. Since the
ridge penalty is deterministic, it does not affect their fluctuations. We
therefore have
\[
\operatorname{Var}
\left(d_{\ell;N}(i,j)\right)
=
\frac{1}
{C_\ell^2N^2(2\ell+1)^2}
\operatorname{Var}
\left[
(X_{\ell;N}^{\prime}X_{\ell;N})_{ij}
\right].
\]
By construction,
\[
(X_{\ell;N}^{\prime}X_{\ell;N})_{ij}
=
\sum_{m=-\ell}^{\ell}
\sum_{t=p+1}^{N+p}
a_{\ell,m}(t-i)a_{\ell,m}(t-j).
\]
For fixed $\ell$, the processes corresponding to distinct values of $m$
are independent and identically distributed. Hence
\[
\begin{aligned}
&\operatorname{Var}
\left[
(X_{\ell;N}^{\prime}X_{\ell;N})_{ij}
\right]
\\
&\qquad=
\sum_{m=-\ell}^{\ell}
\operatorname{Var}
\left[
\sum_{t=p+1}^{N+p}
a_{\ell,m}(t-i)a_{\ell,m}(t-j)
\right].
\end{aligned}
\]

Recall that
\[
C_\ell(h)
=
\mathbb{E}
\left[
a_{\ell,m}(t)a_{\ell,m}(t+h)
\right]
=
C_\ell\rho_\ell(h)
\]
is the temporal autocovariance function. Since the harmonic
coefficients are centered Gaussian, Isserlis' formula yields
\[
\begin{aligned}
&\operatorname{Cov}
\Big(
a_{\ell,m}(t-i)a_{\ell,m}(t-j),
a_{\ell,m}(s-i)a_{\ell,m}(s-j)
\Big)
\\
&\qquad=
C_\ell(t-s)^2
+
C_\ell(t-s+i-j)
C_\ell(t-s+j-i).
\end{aligned}
\]
Consequently,
\[
\begin{aligned}
&\operatorname{Var}
\left[
\sum_{t=p+1}^{N+p}
a_{\ell,m}(t-i)a_{\ell,m}(t-j)
\right]
\\
&\quad=
\sum_{t,s=p+1}^{N+p}
\Big[
C_\ell(t-s)^2
+
C_\ell(t-s+i-j)
C_\ell(t-s+j-i)
\Big].
\end{aligned}
\]
Putting $h=t-s$ and using
\[
\sum_{t,s=p+1}^{N+p}f(t-s)
=
\sum_{h=1-N}^{N-1}
(N-|h|)f(h),
\]
we obtain
\[
\begin{aligned}
&\operatorname{Var}
\left[
\sum_{t=p+1}^{N+p}
a_{\ell,m}(t-i)a_{\ell,m}(t-j)
\right]
\\
&\quad\leq
NC_\ell^2
\sum_{h\in\mathbb Z}
\left[
\rho_\ell(h)^2
+
\left|
\rho_\ell(h+i-j)
\rho_\ell(h+j-i)
\right|
\right].
\end{aligned}
\]

By Cauchy--Schwarz, the second sum is at most the first. By Parseval's identity, $\sum_{h\in\mathbb Z}\rho_\ell(h)^2=2\pi\int_{-\pi}^{\pi}f_\ell(\lambda)^2\,d\lambda\le2\pi\sup_\lambda f_\ell(\lambda)$, since $\int_{-\pi}^{\pi}f_\ell=1$. Finally $f_\ell(\lambda)=(C_{\ell;Z}/C_\ell)/(2\pi|p_\ell(e^{\mathrm i\lambda})|^{2})$, and Remark~\ref{rem:conditions} gives $C_{\ell;Z}/C_\ell\le C_Z^{+}$ and $p_\ell$ bounded away from zero on the unit circle, uniformly in $\ell$. Hence $\sup_{\ell\ge0}\sum_{h\in\mathbb Z}\rho_\ell(h)^2<\infty$.
It follows that
\[
\operatorname{Var}
\left[
\sum_{t=p+1}^{N+p}
a_{\ell,m}(t-i)a_{\ell,m}(t-j)
\right]
\leq
CN C_\ell^2
\]
uniformly in $\ell$ and $N$. Summing over the $2\ell+1$ independent
harmonic modes gives
\[
\operatorname{Var}
\left[
(X_{\ell;N}^{\prime}X_{\ell;N})_{ij}
\right]
\leq
CN(2\ell+1)C_\ell^2.
\]
Consequently,
\[
\operatorname{Var}
\left(d_{\ell;N}(i,j)\right)
\leq
\frac{C}{N(2\ell+1)},
\]
which proves \eqref{eq:design_entry_variance}.

We next turn to the score. For every $m$, define
\[
\mathbf a_{\ell,m}(t-1)
=
\left(
a_{\ell,m}(t-1),
\ldots,
a_{\ell,m}(t-p)
\right)^\prime.
\]
Then
\[
U_{\ell;N}
=
\frac{1}
{C_\ell\sqrt{N(2\ell+1)}}
\sum_{m=-\ell}^{\ell}
\sum_{t=p+1}^{N+p}
\mathbf a_{\ell,m}(t-1)
a_{\ell,m;Z}(t).
\]

For $i=1,\ldots,p$, write
\[
u_{\ell;N}(i)
=
\frac{1}
{C_\ell\sqrt{N(2\ell+1)}}
\sum_{m=-\ell}^{\ell}
\sum_{t=p+1}^{N+p}
a_{\ell,m}(t-i)
a_{\ell,m;Z}(t).
\]
Since the innovation $a_{\ell,m;Z}(t)$ is independent of the past and
has variance $C_{\ell;Z}$, the score is centered. Moreover,
\[
\begin{aligned}
\mathbb E
\left[
u_{\ell;N}(i)u_{\ell;N}(j)
\right]
&=
\frac{C_{\ell;Z}}
{C_\ell^2 N(2\ell+1)}
\sum_{m=-\ell}^{\ell}
\sum_{t=p+1}^{N+p}
\mathbb E
\left[
a_{\ell,m}(t-i)a_{\ell,m}(t-j)
\right]
\\
&=
\frac{C_{\ell;Z}}{C_\ell}
\rho_\ell(i-j).
\end{aligned}
\]
Thus
\begin{equation}
\label{eq:score_covariance}
\operatorname{Cov}(U_{\ell;N})
=
\frac{C_{\ell;Z}}{C_\ell}
\Sigma_\ell.
\end{equation}
In particular, the uniform bounds established above imply
\[
\sup_{\ell\geq0}
\max_{1\leq i\leq p}
\mathbb E[u_{\ell;N}(i)^2]
<\infty.
\]

The score variables are finite sums of products of two jointly Gaussian
centered variables, $a_{\ell,m}(t-i)$ and $a_{\ell,m;Z}(t)$, which are
uncorrelated because the innovation $a_{\ell,m;Z}(t)$ is independent of the
past. They therefore belong to the second Wiener chaos generated by the
innovation sequence, and their fourth moments are determined by second moments
and fourth cumulants. We bound the latter directly.

Fix $c\in\mathbb R^p$ and write $\varepsilon_m(t)=a_{\ell,m;Z}(t)$. By
\textbf{(A2)} the process has the causal representation
$a_{\ell,m}(t)=\sum_{k\ge0}\psi_{\ell,k}\,\varepsilon_m(t-k)$, where
$\sum_k\psi_{\ell,k}z^k=1/p_\ell(z)$. Since $p_\ell(z)=\prod_i(1-z/z_i)$, the product running over its at most $p$ roots, with
$|z_i|>1+\delta$, the coefficients satisfy
$|\psi_{\ell,k}|\le K_\psi(1+\delta/2)^{-k}$ with $K_\psi$ independent of $\ell$.
Consequently
\[
\begin{gathered}
\sum_{i=1}^pc_i\,a_{\ell,m}(t-i)=\sum_{k\ge1}\omega_k\,\varepsilon_m(t-k),
\\
W_1:=\sum_{k\ge1}|\omega_k|\le C\|c\|,
\qquad
W_2:=\sum_{k\ge1}\omega_k^2\le C\|c\|^2 ,
\end{gathered}
\]
and
$c^{\prime}U_{\ell;N}=(C_\ell\sqrt{N(2\ell+1)})^{-1}\sum_{m}Q_m$ with
\[
Q_m=\sum_{t=p+1}^{N+p}\varepsilon_m(t)\sum_{k\ge1}\omega_k\varepsilon_m(t-k)
=C_{\ell;Z}\,\xi_m^{\prime}H\,\xi_m ,
\]
where $\xi_m=(\varepsilon_m(s)/\sqrt{C_{\ell;Z}})_{s\le N+p}$ has independent
standard Gaussian entries and $H$ is the symmetric matrix with
$H_{ts}=H_{st}=\omega_{t-s}/2$ whenever $s<t$ and $t\in\{p+1,\ldots,N+p\}$, and
$H_{ts}=0$ otherwise. The row sums of $|H|$ are at most $W_1$, so
$\|H\|_{\mathrm{op}}\le W_1$ (Schur test), and $\|H\|_{\mathrm F}^2=NW_2/2$.
For a quadratic form in standard Gaussian variables
$\operatorname{Cum}_4(\xi^{\prime}H\xi)=48\operatorname{tr}(H^4)$, and
$\operatorname{tr}(H^4)=\|H^2\|_{\mathrm F}^2\le\|H\|_{\mathrm{op}}^2\|H\|_{\mathrm F}^2$.
Hence
\[
\operatorname{Cum}_4(Q_m)\le 24\,C_{\ell;Z}^4\,W_1^2W_2\,N .
\]
The processes $m=-\ell,\ldots,\ell$ are independent, and cumulants of
independent sums add. Therefore
\[
\operatorname{Cum}_4\!\left[c^{\prime}U_{\ell;N}\right]
=\frac{(2\ell+1)\operatorname{Cum}_4(Q_m)}{C_\ell^4N^2(2\ell+1)^2}
\le \Bigl(\frac{C_{\ell;Z}}{C_\ell}\Bigr)^4\frac{24\,W_1^2W_2}{N(2\ell+1)}
\le\frac{C\|c\|^4}{N(2\ell+1)},
\]
by \eqref{eq:CZ_over_C_bounds}. This proves \eqref{eq:score_cumulant_bound}.
Finally, $v^{\prime}\widetilde U_{\ell;N}^{\tau}=(S_\ell^{\tau,N}v)^{\prime}U_{\ell;N}$
and $\|S_\ell^{\tau,N}v\|\le\|\Sigma_\ell^{-1}\|_{\mathrm{op}}\|v\|$, because
$\Sigma_\ell^{\tau,N}\succeq\Sigma_\ell$; this gives
\eqref{eq:score_cumulant_tilde}.
\end{proof}

\begin{remark}
\label{rem:cumulant_exact}
An exact closed formula for $\operatorname{Cum}_4[u_{\ell;N}(i)]$ would require all
the contractions between the innovation $\varepsilon_m(t)$ and the later values
$a_{\ell,m}(s-j)$, $s>t$, which do not vanish. For instance for $p=1$ and
$\varphi_{\ell,1}=0$ the fourth cumulant of the normalized score is
$18/(N(2\ell+1))$ up to boundary effects, and not
$6/(N(2\ell+1))$. Only the order $1/(N(2\ell+1))$ matters for the Stein--Malliavin
argument, and this is what \eqref{eq:score_cumulant_bound} provides.
\end{remark}

The preceding lemma also yields the fourth-moment bound for the normalized
score that will be used in the stochastic linearization. Indeed, since
$u_{\ell;N}(i)$ is centered,
\[
\mathbb E[u_{\ell;N}(i)^4]
=
3\mathbb E[u_{\ell;N}(i)^2]^2
+
\operatorname{Cum}_4[u_{\ell;N}(i)].
\]
The covariance bound \eqref{eq:score_covariance} and
\eqref{eq:score_cumulant_bound} with $c=e_i$ therefore give
\[
\sup_{\ell\geq0}
\sup_{N>p}
\mathbb E[u_{\ell;N}(i)^4]
<\infty.
\]
Since $p$ is fixed,
\begin{equation}
\label{eq:score_fourth_moment}
\sup_{\ell\geq0}
\sup_{N>p}
\mathbb E
\|U_{\ell;N}\|^4
<\infty.
\end{equation}

We now control the inverse of the empirical design matrix. The
columns of $X_{\ell,m;N}$ are lagged copies of the same series and its rows are dependent, so that
$X_{\ell;N}^{\prime}X_{\ell;N}$ is not a (scaled) Wishart matrix, even for $p=1$ unless $\varphi_{\ell,1}=0$,
and the inverse-Wishart formula of~\cite{matsumoto12} does not apply to
it directly. We therefore proceed through a small-ball argument.

\begin{lemma}[Inverse moments of the empirical design]
\label{lem:inverse_moment}
Assume \textbf{(A1)}--\textbf{(A2)} and let $M_0(p)=4p(p+5)$. There exists $C>0$, independent of $\ell$, $N$ and
$\tau_\ell^{(N)}\ge0$, such that, whenever $N(2\ell+1)\geq M_0(p)$,
\begin{equation}
\mathbb E\,\|D_{\ell;N}^{-1}\|_{\mathrm{op}}^4\leq C .
\end{equation}
\end{lemma}

\begin{proof}
Since $\tau_\ell^{(N)}\ge0$, it suffices to bound $\lambda_{\min}(X_{\ell;N}^{\prime}X_{\ell;N})$
from below. Write $M=N(2\ell+1)$ and $s_t=(a_{\ell,m}(t),\ldots,a_{\ell,m}(t-p+1))^{\prime}$.

\emph{(i) a sub-sample of rows with Markov structure.}
Let $w_{m,k}=s_{pk}$, $k=1,\ldots,K$ with $K=\lceil N/p\rceil$; the vector $w_{m,k}$
is the regressor of the equation with response $a_{\ell,m}(pk+1)$, that is, the $(p(k-1)+1)$-th row of $X_{\ell,m;N}$, and $p(k-1)+1\le N$. Then
$X_{\ell;N}^{\prime}X_{\ell;N}\succeq\widetilde S:=\sum_{m}\sum_{k=1}^Kw_{m,k}w_{m,k}^{\prime}$.
Because $s_t=Fs_{t-1}+e_1\varepsilon_m(t)$, with $F$ the companion matrix of
$p_\ell$, we have $w_{m,k}=F^pw_{m,k-1}+J\,\boldsymbol\varepsilon_{m,k}$, where
$\boldsymbol\varepsilon_{m,k}=(\varepsilon_m(pk),\ldots,\varepsilon_m(pk-p+1))^{\prime}$
is independent of $\mathcal F_{m,k-1}=\sigma(\varepsilon_m(s):s\le p(k-1))$, with
$w_{m,k-1}$ being $\mathcal F_{m,k-1}$-measurable, and
$J=[e_1,Fe_1,\ldots,F^{p-1}e_1]$. The matrix $J$ is unit upper triangular with
entries bounded uniformly in $\ell$, hence $JJ^{\prime}\succeq c_JI_p$ with $c_J>0$
independent of $\ell$. The processes with different $m$ are independent.
Put $K_{\rm tot}=(2\ell+1)K\ge M/p$ and $\sigma_0^2=C_{\ell;Z}c_J$.

\emph{(ii) one direction.} For a unit vector $\gamma$ and $\theta>0$,
conditioning successively on $\mathcal F_{m,k-1}$ and using
$\mathbb E e^{-\theta x^2}\le(1+2\theta\sigma^2)^{-1/2}$ for $x\sim\mathcal N(\mu,\sigma^2)$,
\[
\mathbb E\exp\Bigl(-\theta\,\gamma^{\prime}\widetilde S\gamma\Bigr)\le(1+2\theta\sigma_0^2)^{-K_{\rm tot}/2}.
\]
Markov's inequality with $2\theta\sigma_0^2=K_{\rm tot}\sigma_0^2/s-1$ gives, for
$0<s\le\sigma_0^2K_{\rm tot}$,
\begin{equation}
\label{eq:small_ball_direction}
\mathbb P(\gamma^{\prime}\widetilde S\gamma\le s)\le\Bigl(\frac{e\,s}{\sigma_0^2K_{\rm tot}}\Bigr)^{K_{\rm tot}/2}.
\end{equation}

\emph{(iii) all directions.} Let $T=\operatorname{tr}\widetilde S\ge\|\widetilde S\|_{\mathrm{op}}$.
Writing $\varepsilon_m=\sqrt{C_{\ell;Z}}\,\xi_m$ with $\xi_m$ standard Gaussian, $T$ is
a quadratic form $T=C_{\ell;Z}\,\xi^{\prime}H_T\xi$ in the independent Gaussian vector $\xi$,
where each $a_{\ell,m}(t)$ enters at most once and is a causal filter of
$\xi_m$ with summable coefficients (see the proof of
Lemma~\ref{lem:ridge_moments}); hence $\|H_T\|_{\mathrm{op}}\le C$,
$\operatorname{tr}H_T\le CK_{\rm tot}$ and $\|H_T\|_{\mathrm F}^2\le CK_{\rm tot}$, uniformly in $\ell$. Since $\xi$ is infinite-dimensional, the Hanson--Wright inequality below is applied to the quadratic forms obtained by truncating the causal filters at a finite lag, which satisfy the same bounds uniformly in the lag and converge to $T$ in $L^2$; the tail bound then passes to $T$ as the lag grows.
Recall also $C_{\ell;Z}/C_\ell\le C_Z^+$ by \eqref{eq:CZ_over_C_bounds}.
The Hanson--Wright
inequality (see \cite{vershynin2018high}, Thm.~6.2.1) yields constants
$C_2,c_2>0$ with
\begin{equation}
\label{eq:trace_tail}
\mathbb P\bigl(T\ge C_2C_\ell K_{\rm tot}\,x\bigr)\le2e^{-c_2K_{\rm tot}x},\qquad x\ge1 .
\end{equation}
On the event $\{\lambda_{\min}(\widetilde S)\le C_\ell s,\ T\le C_\ell t\}$ there is a
point $\gamma_0$ of an $\epsilon$-net of the unit sphere, $\epsilon=\sqrt{s/t}$, such that
$\gamma_0^{\prime}\widetilde S\gamma_0\le4C_\ell s$; the net has at most
$(1+2\sqrt{t/s})^p$ points. By \eqref{eq:small_ball_direction}, for
$4s\le\sigma_*^2K_{\rm tot}$ with $\sigma_*^2=\sigma_0^2/C_\ell\ge c_Zc_J$,
\begin{equation}
\label{eq:lmin_tail}
\mathbb P\bigl(\lambda_{\min}(\widetilde S)\le C_\ell s\bigr)
\le\mathbb P(T>C_\ell t)+\Bigl(1+2\sqrt{t/s}\Bigr)^p\Bigl(\frac{4e\,s}{\sigma_*^2K_{\rm tot}}\Bigr)^{K_{\rm tot}/2}.
\end{equation}

\emph{(iv) integration.} With $\Lambda=\lambda_{\min}(\widetilde S)/C_\ell$,
$\mathbb E\Lambda^{-4}=\int_0^\infty4s^{-5}\mathbb P(\Lambda\le s)\,ds$. Let
$s_1=c_*K_{\rm tot}$, $c_*=\sigma_*^2/(16e)$. For $s>s_1$ the integral is at most
$s_1^{-4}=c_*^{-4}K_{\rm tot}^{-4}$. For $s\le s_1$ use \eqref{eq:lmin_tail} with
$t=C_2K_{\rm tot}\max\{1,1/(K_{\rm tot}s)\}$: by \eqref{eq:trace_tail}, the first
term is at most $2e^{-c_2K_{\rm tot}}$ if $s\ge1/K_{\rm tot}$ and $2e^{-c_2/s}$ otherwise,
and the net factor is at most $C(K_{\rm tot}/s)^{p/2}$ resp. $Cs^{-p}$. Since
$4ec_*/\sigma_*^2<1$ and $K_{\rm tot}>2p+8$ (which is implied by
$N(2\ell+1)\ge M_0(p)$), all the corresponding integrals are bounded by
$CK_{\rm tot}^{-4}$ (the polynomial singularities at $s=0$ are integrable
against the factors $s^{K_{\rm tot}/2}$ resp. $e^{-c_2/s}$, and
$K_{\rm tot}^4e^{-c_2K_{\rm tot}}\le CK_{\rm tot}^{-4}$). Hence $\mathbb E\Lambda^{-4}\le CK_{\rm tot}^{-4}\le Cp^4M^{-4}$. Finally
$D_{\ell;N}\succeq X_{\ell;N}^{\prime}X_{\ell;N}/(C_\ell M)\succeq\widetilde S/(C_\ell M)$ gives
$\|D_{\ell;N}^{-1}\|_{\mathrm{op}}\le M/\Lambda$, so that
$\mathbb E\|D_{\ell;N}^{-1}\|_{\mathrm{op}}^4\le M^4\,\mathbb E\Lambda^{-4}\le Cp^4$.
\end{proof}

We now establish the stochastic linearization of the ridge estimator.

\begin{lemma}[Stochastic linearization and mean-square bound]
\label{lem:ridge_linearization}

Assume \textbf{(A1)}--\textbf{(A2)} and suppose that
$N(2\ell+1)\ge M_0(p)$. Then there exists a constant $C>0$, independent of
$\ell$, $N$ and $\tau_\ell^{(N)}\ge0$, such that
\begin{equation}
\label{eq:ridge_mse}
\mathbb{E}
\left\|
\widehat{\boldsymbol{\phi}}_{\ell;N}^{\mathrm{ridge}}
-
\boldsymbol{\phi}_\ell
\right\|^2
\leq
\frac{C}{N(2\ell+1)}
+
C\,r_{\ell,N}^2\,\|\boldsymbol{\phi}_\ell\|^2,
\end{equation}
and
\begin{equation}
\label{eq:ridge_linearization}
\begin{aligned}
\mathbb{E}
\Bigg\|
&\sqrt{N(2\ell+1)}
\left(
\widehat{\boldsymbol{\phi}}_{\ell;N}^{\mathrm{ridge}}
-
\boldsymbol{\phi}_\ell
\right)
\\
&\qquad-
(\Sigma_\ell^{\tau,N})^{-1}
\left(
U_{\ell;N}
-
\frac{\tau_\ell^{(N)}}
{C_\ell\sqrt{N(2\ell+1)}}
\boldsymbol{\phi}_\ell
\right)
\Bigg\|
\\
&\leq
\frac{C}{\sqrt{N(2\ell+1)}}
\left[
1+
\frac{\tau_\ell^{(N)}}
{C_\ell\sqrt{N(2\ell+1)}}\,\|\boldsymbol{\phi}_\ell\|
\right].
\end{aligned}
\end{equation}
Note that $\tau_\ell^{(N)}/(C_\ell\sqrt{N(2\ell+1)})=r_{\ell,N}\sqrt{N(2\ell+1)}$.
In particular, the right-hand side of
\eqref{eq:ridge_linearization} is of order $\{N(2\ell+1)\}^{-1/2}\bigl(1+\sqrt{N(2\ell+1)}\,r_{\ell,N}\bigr)$.
\end{lemma}

\begin{proof}
Write $M=N(2\ell+1)$ and recall $R_{\ell;N}=U_{\ell;N}-r_{\ell,N}\sqrt M\,\boldsymbol\phi_\ell$ and the decomposition \eqref{eq:ridge_decomposition}. The quantity to be bounded in \eqref{eq:ridge_linearization} is $\|[D_{\ell;N}^{-1}-(\Sigma_\ell^{\tau,N})^{-1}]R_{\ell;N}\|$, and
\[
D_{\ell;N}^{-1}-(\Sigma_\ell^{\tau,N})^{-1}
=\left[I_p-(\Sigma_\ell^{\tau,N})^{-1}D_{\ell;N}\right]D_{\ell;N}^{-1}.
\]
Hence
\begin{equation}
\label{eq:ridge_remainder_bound}
\begin{aligned}
\big\|
D_{\ell;N}^{-1}R_{\ell;N}
-
(\Sigma_\ell^{\tau,N})^{-1}R_{\ell;N}
\big\|
\leq&
\big\|
I_p-
(\Sigma_\ell^{\tau,N})^{-1}D_{\ell;N}
\big\|_{\mathrm{op}}
\\
&\times
\|D_{\ell;N}^{-1}\|_{\mathrm{op}}
\|R_{\ell;N}\|.
\end{aligned}
\end{equation}

Since $\mathbb E[D_{\ell;N}]=\Sigma_\ell^{\tau,N}$ (the regression has exactly $N$ observations per mode),
\[
I_p-
(\Sigma_\ell^{\tau,N})^{-1}D_{\ell;N}
=
(\Sigma_\ell^{\tau,N})^{-1}
\left(
\Sigma_\ell^{\tau,N}-D_{\ell;N}
\right),
\]
and $\Sigma_\ell^{\tau,N}\succeq\Sigma_\ell$ gives
$\|(\Sigma_\ell^{\tau,N})^{-1}\|_{\mathrm{op}}\le\|\Sigma_\ell^{-1}\|_{\mathrm{op}}\le C$.
Since $p$ is fixed, $\|A\|_{\mathrm{op}}^2\le\|A\|_{\mathrm F}^2=\sum_{i,j}A_{ij}^2$, and
the first assertion of Lemma~\ref{lem:ridge_moments} thus gives
\begin{equation}
\mathbb E
\left\|
I_p-
(\Sigma_\ell^{\tau,N})^{-1}D_{\ell;N}
\right\|_{\mathrm{op}}^2
\leq
\frac{C}{N(2\ell+1)}.
\end{equation}
By Lemma~\ref{lem:inverse_moment}, $\mathbb E\|D_{\ell;N}^{-1}\|_{\mathrm{op}}^4\le C$.
By \eqref{eq:score_fourth_moment} and $\sup_\ell\|\boldsymbol\phi_\ell\|<\infty$,
\[
\mathbb E\|R_{\ell;N}\|^4
\leq
C
\left[
1+
\bigl(r_{\ell,N}\sqrt{M}\,\|\boldsymbol\phi_\ell\|\bigr)^4
\right].
\]
Applying H\"older's inequality (exponents $2,4,4$) to
\eqref{eq:ridge_remainder_bound} yields
\eqref{eq:ridge_linearization}.

For \eqref{eq:ridge_mse}, write
$\widehat{\boldsymbol{\phi}}_{\ell;N}^{\mathrm{ridge}}-\boldsymbol{\phi}_\ell
=M^{-1/2}D_{\ell;N}^{-1}U_{\ell;N}-r_{\ell,N}D_{\ell;N}^{-1}\boldsymbol\phi_\ell$.
By H\"older's inequality, Lemma~\ref{lem:inverse_moment} and
\eqref{eq:score_fourth_moment},
$\mathbb E\|M^{-1/2}D_{\ell;N}^{-1}U_{\ell;N}\|^2\le C/M$, and
$\mathbb E\|r_{\ell,N}D_{\ell;N}^{-1}\boldsymbol\phi_\ell\|^2\le C\,r_{\ell,N}^2\|\boldsymbol\phi_\ell\|^2$.
This proves \eqref{eq:ridge_mse} and completes the proof.
\end{proof}

\begin{proposition}[Ridge at small effective sample size]
\label{prop:ridge_small_sample}
Assume \textbf{(A1)}--\textbf{(A2)}. Fix $r_0>0$ and let $\ell\ge0$, $N\ge1$ be such that $r_{\ell,N}\ge r_0$ (no lower bound on $M=N(2\ell+1)$ is required, in particular $M<M_0(p)$ and even $M<p$ are allowed). Then
\begin{equation}
\label{eq:ridge_small_sample}
\mathbb E\big\|\widehat{\boldsymbol\phi}^{\mathrm{ridge}}_{\ell;N}-\boldsymbol\phi_\ell\big\|^2
\le\frac{2pC_Z^{+}}{M\,r_{\ell,N}^2}+2\|\boldsymbol\phi_\ell\|^2 ,
\end{equation}
where $C_Z^{+}$ is the constant in \eqref{eq:CZ_over_C_bounds}. Consequently \eqref{eq:ridge_mse} holds for every $\ell\ge0$ and $N\ge1$ with $r_{\ell,N}\ge r_0$, with a constant $C=C(r_0,p,C_Z^{+})$ in place of the one of Lemma~\ref{lem:ridge_linearization}.
\end{proposition}

\begin{proof}
Since $X'X\succeq0$, $D_{\ell;N}\succeq r_{\ell,N}I_p$ deterministically, so that $\|D_{\ell;N}^{-1}\|_{\mathrm{op}}\le r_{\ell,N}^{-1}$ and $\|r_{\ell,N}D_{\ell;N}^{-1}\|_{\mathrm{op}}\le1$. As in the proof of Lemma~\ref{lem:ridge_linearization}, $\widehat{\boldsymbol\phi}^{\mathrm{ridge}}_{\ell;N}-\boldsymbol\phi_\ell=M^{-1/2}D_{\ell;N}^{-1}U_{\ell;N}-r_{\ell,N}D_{\ell;N}^{-1}\boldsymbol\phi_\ell$, hence
\[
\|\widehat{\boldsymbol\phi}^{\mathrm{ridge}}_{\ell;N}-\boldsymbol\phi_\ell\|^2\le\frac{2\|U_{\ell;N}\|^2}{M\,r_{\ell,N}^2}+2\|\boldsymbol\phi_\ell\|^2 .
\]
The innovations are centered, independent over time and modes, and independent of the past; therefore the cross terms in $\mathbb E\|U_{\ell;N}\|^2$ vanish and $\mathbb E\|U_{\ell;N}\|^2=(C_{\ell;Z}/C_\ell^{2}M)\,\mathbb E\operatorname{tr}(X_{\ell;N}'X_{\ell;N})=(C_{\ell;Z}/C_\ell)\operatorname{tr}\Sigma_\ell=pC_{\ell;Z}/C_\ell\le pC_Z^{+}$, using $\mathbb E[X'X]=C_\ell M\Sigma_\ell$ and the unit diagonal of $\Sigma_\ell$. This gives \eqref{eq:ridge_small_sample}. For the last assertion, $2\|\boldsymbol\phi_\ell\|^2\le 2r_0^{-2}\,r_{\ell,N}^2\|\boldsymbol\phi_\ell\|^2$ and $2pC_Z^+/(Mr_{\ell,N}^2)\le 2pC_Z^+r_0^{-2}/M$.
\end{proof}

\begin{remark}[Interpretation]
\label{rem:ridge_small_sample}
Proposition~\ref{prop:ridge_small_sample} is qualitative (its constants are far from sharp), but it holds for \emph{all} sample sizes, whereas the least squares estimator is not even uniquely defined when $M<p$ and Lemma~\ref{lem:inverse_moment} only covers $M\ge M_0(p)$. With the degree-scaled penalty, $r_{\ell,N}=\lambda_N/(4\pi C_\ell N)$ depends on $\ell$ only through $C_\ell$, so $r_{\ell,N}\ge r_0$ is the regime of small $N$, large $\lambda_N$, or high degrees when $C_\ell$ decays, where the numerical gains of ridge over least squares are observed (Figures~\ref{fig:ols_ridge} and~\ref{fig:ridge_lasso}); the minimax rate of Section~\ref{sec:risk_minimax} does not capture this benefit (Remark~\ref{rem:admissible_lambda}).
\end{remark}

\subsection{Central limit theorem for the ridge estimator}
\label{subsec:ridge_clt}

We now establish the central limit behavior of the ridge estimator, following the strategy of~\cite{cm21}: the random inverse of the empirical design is replaced by its deterministic counterpart through Lemma~\ref{lem:ridge_linearization}, and the leading term, which belongs to the second Wiener chaos, is treated by the Nourdin--Peccati Stein--Malliavin method (see~\cite{nourdinpeccati2012}) through its fourth cumulants.

Put $b_{\ell;N}^{\mathrm{ridge}}=r_{\ell,N}\sqrt{N(2\ell+1)}\,\boldsymbol{\phi}_\ell$, so that $R_{\ell;N}=U_{\ell;N}-b_{\ell;N}^{\mathrm{ridge}}$, recall $\widetilde U_{\ell;N}^{\tau}=(\Sigma_\ell^{\tau,N})^{-1}U_{\ell;N}$ from Lemma~\ref{lem:ridge_moments}, and define
\[
B_{\ell;N}^{\mathrm{ridge}}=(\Sigma_\ell^{\tau,N})^{-1}b_{\ell;N}^{\mathrm{ridge}};
\]
$\widetilde U_{\ell;N}^{\tau}$ and $B_{\ell;N}^{\mathrm{ridge}}$ are the leading stochastic term and the deterministic ridge bias on the normalized scale. Since $(\Sigma_\ell^{\tau,N})^{-1}R_{\ell;N}=\widetilde U_{\ell;N}^{\tau}-B_{\ell;N}^{\mathrm{ridge}}$, the decomposition \eqref{eq:ridge_decomposition} reads
\begin{equation}
\label{eq:ridge_clt_decomposition}
\sqrt{N(2\ell+1)}
\left(
\widehat{\boldsymbol{\phi}}_{\ell;N}^{\mathrm{ridge}}
-
\boldsymbol{\phi}_\ell
\right)
=
\widetilde U_{\ell;N}^{\tau}
-
B_{\ell;N}^{\mathrm{ridge}}
+
\mathcal R_{\ell;N}^{\mathrm{ridge}},
\end{equation}
where
\begin{equation}
\mathcal R_{\ell;N}^{\mathrm{ridge}}
=
\left[
D_{\ell;N}^{-1}
-
(\Sigma_\ell^{\tau,N})^{-1}
\right]
R_{\ell;N}.
\end{equation}

We shall repeatedly use the following normal approximation on the second
Wiener chaos, in which the multivariate bound is expressed through the
fourth cumulants of the components only.
It is a consequence of the results of~\cite{nourdinpeccati2012,nourdinpeccatireveillac2010}, and we include a short proof for completeness.

\begin{lemma}[Gaussian approximation on the second Wiener chaos]
\label{lem:chaos_gauss}
Let $F=(F_1,\ldots,F_d)^{\prime}$ be a centered random vector whose components
belong to the second Wiener chaos of an isonormal Gaussian process, with
nonsingular covariance matrix $\Gamma=\mathbb E[FF^{\prime}]$, and let
$\kappa_a=\operatorname{Cum}_4(F_a)$. Then
\begin{enumerate}[label=(\roman*)]
\item if $d=1$ and $\Gamma=\sigma^2$,
$d_{\mathrm W}\bigl(F,\mathcal N(0,\sigma^2)\bigr)\le\sigma^{-1}\sqrt{\kappa_1/(3\pi)}$;
\item for general $d$,
\[
d_{\mathrm W}\bigl(F,\mathcal N_d(0,\Gamma)\bigr)
\le
\|\Gamma^{-1}\|_{\mathrm{op}}\,\|\Gamma\|_{\mathrm{op}}^{1/2}\,
\frac{1}{\sqrt6}\sum_{a=1}^{d}\sqrt{\kappa_a}.
\]
\end{enumerate}
\end{lemma}

\begin{proof}
(i) is the fourth-moment bound of Nourdin and Peccati for the Wasserstein
distance in the second chaos (see \cite{nourdinpeccati2012}, Ch.~5, and the
formulation used in \cite{cm21}). For (ii), the multivariate Stein--Malliavin
bound (see~\cite{nourdinpeccatireveillac2010} and \cite{nourdinpeccati2012}, Thm.~6.1.2) gives
$d_{\mathrm W}(F,\mathcal N_d(0,\Gamma))\le\|\Gamma^{-1}\|_{\mathrm{op}}\|\Gamma\|_{\mathrm{op}}^{1/2}
\bigl(\sum_{a,b}\mathbb E[(\Gamma_{ab}-\tfrac12\langle DF_a,DF_b\rangle)^2]\bigr)^{1/2}$.
Write $F_a=I_2(f_a)$ with $f_a$ symmetric, identified with a symmetric
Hilbert--Schmidt operator $H_a$. Then
$\tfrac12\langle DF_a,DF_b\rangle-\Gamma_{ab}=2I_2(f_a\otimes_1f_b)$, so that
$\mathbb E[(\Gamma_{ab}-\tfrac12\langle DF_a,DF_b\rangle)^2]\le8\|f_a\otimes_1f_b\|^2
=8\operatorname{tr}(H_a^2H_b^2)\le8\|H_a^2\|_{\mathrm F}\|H_b^2\|_{\mathrm F}$.
Since $\kappa_a=48\operatorname{tr}(H_a^4)=48\|H_a^2\|_{\mathrm F}^2$, this is at most
$\sqrt{\kappa_a\kappa_b}/6$, and summing over $a,b$ gives (ii).
\end{proof}

The next theorem gives the fixed-degree central limit theorem. The
normalization is the effective sample size $N(2\ell+1)$, reflecting the
multiplicity of the spherical harmonic degree.

\begin{theorem}[Fixed-degree central limit theorem]
\label{thm:ridge_fixed_degree_clt}

Let $\ell\geq0$ be fixed. Suppose that \textbf{(A1)}--\textbf{(A4)} hold and
assume
\begin{equation}
\label{eq:ridge_bias_fixed_degree}
\frac{\tau_\ell^{(N)}}
{C_\ell\sqrt{N(2\ell+1)}}
\longrightarrow0.
\end{equation}
Then
\begin{equation}
\label{eq:ridge_fixed_degree_clt}
\sqrt{N(2\ell+1)}
\left(
\widehat{\boldsymbol{\phi}}_{\ell;N}^{\mathrm{ridge}}
-
\boldsymbol{\phi}_\ell
\right)
\overset{d}{\longrightarrow}
\mathcal N_p
\left(
0,
\frac{C_{\ell;Z}}{C_\ell}
\Sigma_\ell^{-1}
\right).
\end{equation}

More generally, without imposing \eqref{eq:ridge_bias_fixed_degree},
\begin{equation}
\label{eq:ridge_bias_corrected_clt}
\sqrt{N(2\ell+1)}
\left(
\widehat{\boldsymbol{\phi}}_{\ell;N}^{\mathrm{ridge}}
-
\boldsymbol{\phi}_\ell
\right)
+
B_{\ell;N}^{\mathrm{ridge}}
\overset{d}{\longrightarrow}
\mathcal N_p
\left(
0,
\frac{C_{\ell;Z}}{C_\ell}
\Sigma_\ell^{-1}
\right),
\end{equation}
provided
\[
\frac{\tau_\ell^{(N)}}
{C_\ell N(2\ell+1)}
\longrightarrow0.
\]

\end{theorem}

\begin{proof}
We divide the proof into three steps.

\medskip
\noindent
\textit{(i) replacement of the empirical inverse.}

Write $M=N(2\ell+1)$. Under \eqref{eq:ridge_bias_fixed_degree}, $r_{\ell,N}\sqrt M\to0$, hence $r_{\ell,N}\to0$; the same holds under the condition of the bias-corrected statement, which is precisely $r_{\ell,N}\to0$. In both cases $\Sigma_\ell^{\tau,N}\to\Sigma_\ell$. Since $M\to\infty$ with $N$, Lemma~\ref{lem:ridge_linearization} applies for $N$ large and gives
\[
\mathbb E\|\mathcal R_{\ell;N}^{\mathrm{ridge}}\|
\le\frac{C}{\sqrt M}\bigl[1+r_{\ell,N}\sqrt M\,\|\boldsymbol\phi_\ell\|\bigr]
=C\bigl[M^{-1/2}+r_{\ell,N}\|\boldsymbol\phi_\ell\|\bigr]\longrightarrow0,
\]
that is,
\begin{equation}
\label{eq:ridge_clt_remainder_op}
\mathcal R_{\ell;N}^{\mathrm{ridge}}=o_{\mathbb P}(1).
\end{equation}

\medskip
\noindent
\textit{(ii) Gaussian approximation of the leading stochastic term.}

Since $r_{\ell,N}\to0$, we have $\sup_Nr_{\ell,N}<\infty$, and Proposition~\ref{prop:ridge_quantitative_clt} below, applied with $\ell_N=\ell$, gives for every fixed $v\in\mathbb R^p$
\[
d_{\mathrm W}\bigl(v^\top\widetilde U_{\ell;N}^{\tau},\mathcal N(0,v^\top V_{\ell;N}^{\tau}v)\bigr)=O\bigl((N(2\ell+1))^{-1/2}\bigr)\to0,
\]
where
\[
V_{\ell;N}^{\tau}=\frac{C_{\ell;Z}}{C_\ell}(\Sigma_\ell^{\tau,N})^{-1}\Sigma_\ell(\Sigma_\ell^{\tau,N})^{-1}.
\]
As $\Sigma_\ell^{\tau,N}\to\Sigma_\ell$, $V_{\ell;N}^{\tau}\to(C_{\ell;Z}/C_\ell)\Sigma_\ell^{-1}$, so that
$v^\top\widetilde U_{\ell;N}^{\tau}\overset{d}{\to}\mathcal N(0,(C_{\ell;Z}/C_\ell)\,v^\top\Sigma_\ell^{-1}v)$ for every $v$, and the Cram\'er--Wold device gives
\begin{equation}
\label{eq:ridge_leading_term_clt}
\widetilde U_{\ell;N}^{\tau}
\overset{d}{\longrightarrow}
\mathcal N_p
\left(
0,
\frac{C_{\ell;Z}}{C_\ell}
\Sigma_\ell^{-1}
\right).
\end{equation}

\medskip
\noindent
\textit{(iii) control of the ridge bias.}

The deterministic ridge bias is
\[
B_{\ell;N}^{\mathrm{ridge}}
=
(\Sigma_\ell^{\tau,N})^{-1}
\frac{\tau_\ell^{(N)}}
{C_\ell\sqrt{N(2\ell+1)}}
\boldsymbol{\phi}_\ell.
\]
For fixed $\ell$, the vector $\boldsymbol{\phi}_\ell$ is fixed and
$(\Sigma_\ell^{\tau,N})^{-1}$ is uniformly bounded. Hence
\[
\left\|
B_{\ell;N}^{\mathrm{ridge}}
\right\|
\leq
C
\frac{\tau_\ell^{(N)}}
{C_\ell\sqrt{N(2\ell+1)}}.
\]
Under \eqref{eq:ridge_bias_fixed_degree},
\[
B_{\ell;N}^{\mathrm{ridge}}
\longrightarrow0.
\]
Combining this with
\eqref{eq:ridge_clt_remainder_op} and
\eqref{eq:ridge_leading_term_clt}, Slutsky's theorem gives
\eqref{eq:ridge_fixed_degree_clt}.

For the bias-corrected statement, steps (i) and (ii) used only $r_{\ell,N}\to0$, so $\widetilde U_{\ell;N}^{\tau}+\mathcal R_{\ell;N}^{\mathrm{ridge}}$ is asymptotically $\mathcal N_p(0,(C_{\ell;Z}/C_\ell)\Sigma_\ell^{-1})$, and by \eqref{eq:ridge_clt_decomposition} this is the normalized estimator plus $B_{\ell;N}^{\mathrm{ridge}}$. This gives \eqref{eq:ridge_bias_corrected_clt}.
\end{proof}

The preceding theorem concerns a fixed harmonic degree. For the reconstruction
of the autoregressive operators, however, the harmonic resolution increases
with the sample size. We therefore record the corresponding quantitative
Gaussian approximation for a sequence of harmonic degrees.

\begin{proposition}[Quantitative Gaussian approximation at a growing degree]
\label{prop:ridge_quantitative_clt}

Let $\ell=\ell_N$ be a sequence of harmonic degrees and suppose that
\textbf{(A1)}--\textbf{(A4)} hold.
For every fixed $v\in\mathbb R^p$,
\begin{equation}
\label{eq:ridge_quantitative_score_clt}
d_{\mathrm W}
\left(
v^\top\widetilde U_{\ell_N;N}^{\tau},
\mathcal N
\left(
0,
v^\top V_{\ell_N;N}^{\tau}v
\right)
\right)
\leq
\frac{C\|v\|}
{\sqrt{N(2\ell_N+1)}},
\end{equation}
where $C$ does not depend on $v$, $N$, the sequence $(\ell_N)$ or the penalties, and
\[
V_{\ell_N;N}^{\tau}
=
\frac{C_{\ell_N;Z}}{C_{\ell_N}}
(\Sigma_{\ell_N}^{\tau,N})^{-1}
\Sigma_{\ell_N}
(\Sigma_{\ell_N}^{\tau,N})^{-1}.
\]

\end{proposition}

\begin{proof}
Fix $v\in\mathbb R^p$ and set
\[
W_{\ell_N;N}
=
v^\top\widetilde U_{\ell_N;N}^{\tau}.
\]
By construction, $W_{\ell_N;N}$ belongs to the second Wiener chaos and is
centered. Its variance is
\[
\operatorname{Var}(W_{\ell_N;N})
=
v^\top V_{\ell_N;N}^{\tau}v.
\]

Write $S=(\Sigma_{\ell_N}^{\tau,N})^{-1}$; since $\Sigma_{\ell_N}^{\tau,N}\succeq\Sigma_{\ell_N}$, $\|S\|_{\mathrm{op}}\le c^{-1}$ whatever the penalty. We may assume $v\ne0$, so that $Sv\ne0$.
Since $W_{\ell_N;N}=(Sv)^\top U_{\ell_N;N}$, \eqref{eq:score_cumulant_bound} applied to the vector $Sv$ gives
$\operatorname{Cum}_4(W_{\ell_N;N})\le C\|Sv\|^4/(N(2\ell_N+1))$. Moreover
$V_{\ell_N;N}^{\tau}=(C_{\ell_N;Z}/C_{\ell_N})\,S\Sigma_{\ell_N} S$, so
by \eqref{eq:CZ_over_C_bounds} and the uniform positive definiteness of $\Sigma_\ell$,
\[
\operatorname{Var}(W_{\ell_N;N})=\frac{C_{\ell_N;Z}}{C_{\ell_N}}(Sv)^\top\Sigma_{\ell_N}(Sv)\ge c_Zc\,\|Sv\|^2 .
\]
Lemma~\ref{lem:chaos_gauss}(i) then yields
\[
\begin{aligned}
d_{\mathrm W}\bigl(W_{\ell_N;N},\mathcal N(0,\operatorname{Var}W_{\ell_N;N})\bigr)
&\le\frac{1}{\sqrt{c_Zc}\,\|Sv\|}\sqrt{\frac{C\|Sv\|^4}{3\pi N(2\ell_N+1)}}\\
&=\frac{C'\|Sv\|}{\sqrt{N(2\ell_N+1)}}
\le\frac{C'c^{-1}\|v\|}{\sqrt{N(2\ell_N+1)}},
\end{aligned}
\]
which is \eqref{eq:ridge_quantitative_score_clt}; no bound on $r_{\ell_N,N}$ is needed.
\end{proof}

\begin{corollary}[Coefficient-level vector CLT]
\label{cor:ridge_vector_clt}
Under the conditions of Proposition~\ref{prop:ridge_quantitative_clt}, the
full coefficient vector $\widetilde{U}_{\ell_N;N}^\tau \in \mathbb{R}^p$
satisfies
\[
d_{\mathrm W}\!\left(
(V_{\ell_N;N}^{\tau})^{-1/2}\,\widetilde{U}_{\ell_N;N}^\tau,\;
\mathcal{N}_p(0,I_p)
\right)
=
O\!\left(
\frac{p}{\sqrt{N(2\ell_N+1)}}
\right).
\]
\end{corollary}

\begin{proof}
Let $F=(V_{\ell_N;N}^{\tau})^{-1/2}\widetilde U_{\ell_N;N}^\tau$, whose covariance is $I_p$.
Its $a$-th component is $c_a^{\prime}U_{\ell_N;N}$ with
$c_a=S(V_{\ell_N;N}^{\tau})^{-1/2}e_a$, $S=(\Sigma_{\ell_N}^{\tau,N})^{-1}$, and $\|c_a\|^2\le(c_Zc)^{-1}$ uniformly in the penalty, because
$V_{\ell_N;N}^{\tau}\succeq c_Zc\,S^2$ (as in the proof of
Proposition~\ref{prop:ridge_quantitative_clt}), so that by
\eqref{eq:score_cumulant_bound} $\operatorname{Cum}_4(F_a)\le C/(N(2\ell_N+1))$.
Lemma~\ref{lem:chaos_gauss}(ii) with $\Gamma=I_p$ gives the claim, the
factor $p$ coming from $\sum_{a=1}^p\sqrt{\kappa_a}$. Note that the Cram\'er--Wold
device alone would not suffice, since it does not preserve Wasserstein rates.
\end{proof}

\begin{remark}[Growing degree: the ridge estimator]
\label{rem:ridge_growing_degree}
The decomposition \eqref{eq:ridge_clt_decomposition} holds for every $\ell$, hence for $\ell=\ell_N$. With $M_N=N(2\ell_N+1)\ge N$, and since $\sup_\ell\|\boldsymbol\phi_\ell\|<\infty$, Lemma~\ref{lem:ridge_linearization} (for $M_N\ge M_0(p)$) gives
$\mathbb E\|\mathcal R_{\ell_N;N}^{\mathrm{ridge}}\|\le C\,[M_N^{-1/2}+r_{\ell_N,N}]$, so the random-design contribution is negligible as soon as $r_{\ell_N,N}\to0$. If, in addition, $r_{\ell_N,N}\sqrt{M_N}\,\|\boldsymbol\phi_{\ell_N}\|\to0$, then $\|B_{\ell_N;N}^{\mathrm{ridge}}\|\to0$, and the normalized ridge estimator has the same asymptotic Gaussian behavior as $\widetilde U_{\ell_N;N}^{\tau}$. Quantitatively, by \eqref{eq:ridge_clt_decomposition}, for every fixed $v\in\mathbb R^p$,
\[
\begin{aligned}
&d_{\mathrm W}\Bigl(v^\top\sqrt{M_N}\bigl(\widehat{\boldsymbol\phi}^{\mathrm{ridge}}_{\ell_N;N}-\boldsymbol\phi_{\ell_N}\bigr),\mathcal N\bigl(0,v^\top V^\tau_{\ell_N;N}v\bigr)\Bigr)\\
&\qquad\le C\|v\|\Bigl(M_N^{-1/2}+r_{\ell_N,N}\|\boldsymbol\phi_{\ell_N}\|+r_{\ell_N,N}\sqrt{M_N}\,\|\boldsymbol\phi_{\ell_N}\|\Bigr),
\end{aligned}
\]
so that this bound gives the rate of Proposition~\ref{prop:ridge_quantitative_clt} for the estimator only when $r_{\ell_N,N}\|\boldsymbol\phi_{\ell_N}\|=O(M_N^{-1})$. These per-degree bounds are the input for Section~\ref{sec:functional_clt}, where the accumulated Gaussian error and ridge bias are controlled separately.
\end{remark}

\section[Functional reconstruction and functional CLT]{Functional reconstruction: consistency, bias--variance and functional central limit theorem}
\label{sec:functional_clt}

This section aggregates the per-degree estimators of Section~\ref{sec:ridge_regression} over the first $L_N$ harmonic degrees and studies the
resulting functional estimator of the autoregressive operators. The analysis involves two distinct asymptotic effects, which are treated separately:
the accumulation of the stochastic error over the retained degrees, and the bias due to ridge regularization and to spectral truncation.
Sections~\ref{subsec:functional_reconstruction}--\ref{subsec:functional_bias_variance} define the reconstructed operator and kernel, quantify the truncation bias under Sobolev regularity, and derive a bias--variance decomposition with a Hilbert--Schmidt risk bound, from which consistency under square-summability alone follows; Section~\ref{subsec:functional_ridge_regimes} identifies the negligible, critical and dominant ridge regimes on the functional scale; Section~\ref{subsec:joint_functional_clt} contains the main distributional results: a Wasserstein bound for finitely many weighted linear functionals of the estimation error, with the ridge bias centered explicitly, and a pointwise central limit theorem for the reconstructed kernel with an explicit limit variance; these two results use independence of the innovations across degrees, \textbf{(A1bis)}, because only then the covariance of the leading term is the sum of the per-degree covariances (Remark~\ref{rem:A1bis}).
For the corresponding results for least squares in~\cite{cm21}, and for the position of our contribution with respect to them and to~\cite{cdv21}, see Section~\ref{sec:intro}.
Relative to those results, the ridge estimator is covered with a bounded ridge scale, and the general functional statement imposes no growth restriction linking $L_N$ to $N$, whereas the pointwise statement requires undersmoothing.

%------------------------------------------------------------
\subsection{Functional reconstruction}
\label{subsec:functional_reconstruction}

Let $\Pi_\ell$ denote the orthogonal projection onto the spherical harmonic subspace of degree $\ell$, so that $\Phi_j=\sum_{\ell\ge0}\varphi_{\ell,j}\Pi_\ell$. Recall the truncated operators $\Phi_j^{(L_N)}$ in \eqref{eq:operator_truncation}, with $L_N\to\infty$, and the estimators \eqref{eq:operator_estimator}; from now on the estimator is built from the ridge coefficients and carries the sample size,
$\widehat\Phi_{j,N}^{(L_N)}=\sum_{\ell=0}^{L_N-1}\widehat\varphi_{\ell,j;N}^{\mathrm{ridge}}\Pi_\ell$.
Writing $\widehat\Phi_{j,N}^{(L_N)}-\Phi_j=(\widehat\Phi_{j,N}^{(L_N)}-\Phi_j^{(L_N)})-(\Phi_j-\Phi_j^{(L_N)})$, the orthogonality of the $\Pi_\ell$ and $\operatorname{rank}(\Pi_\ell)=2\ell+1$ give
\begin{equation}
\label{eq:hs_functional_error}
\left\|
\widehat{\Phi}_{j,N}^{(L_N)}-\Phi_j
\right\|_{\mathrm{HS}}^2
=
\underbrace{\sum_{\ell=0}^{L_N-1}
(2\ell+1)
\left(
\widehat{\varphi}_{\ell,j;N}^{\mathrm{ridge}}
-
\varphi_{\ell,j}
\right)^2}_{\text{estimation error}}
+
\underbrace{\sum_{\ell=L_N}^{\infty}
(2\ell+1)\varphi_{\ell,j}^2}_{\text{truncation bias}}.
\end{equation}

Analogously, at the level of the isotropic integral kernels, the kernel associated with $\Phi_j$ is
\[
K_j(z)
=
\sum_{\ell=0}^{\infty}
\frac{2\ell+1}{4\pi}
\varphi_{\ell,j}P_\ell(z),
\qquad z\in[-1,1],
\]
and its ridge-truncated reconstruction is
\[
\widehat K_{j,N}^{(L_N)}(z)
=
\sum_{\ell=0}^{L_N-1}
\frac{2\ell+1}{4\pi}
\widehat{\varphi}_{\ell,j;N}^{\mathrm{ridge}}
P_\ell(z).
\]
Hence
\begin{align}
\widehat K_{j,N}^{(L_N)}(z)-K_j(z)
&=
\sum_{\ell=0}^{L_N-1}
\frac{2\ell+1}{4\pi}
P_\ell(z)
\left(
\widehat{\varphi}_{\ell,j;N}^{\mathrm{ridge}}
-
\varphi_{\ell,j}
\right)
\nonumber\\
&\quad-
\sum_{\ell=L_N}^{\infty}
\frac{2\ell+1}{4\pi}
P_\ell(z)\varphi_{\ell,j}.
\end{align}

For a diagonal Hilbert--Schmidt operator
\[
\Psi=\sum_{\ell=0}^{\infty}\psi_\ell\Pi_\ell,
\]
the corresponding Hilbert--Schmidt pairing is
\begin{equation}
\label{eq:functional_hs_pairing}
\left\langle
\widehat{\Phi}_{j,N}^{(L_N)}-\Phi_j^{(L_N)},
\Psi
\right\rangle_{\mathrm{HS}}
=
\sum_{\ell=0}^{L_N-1}
(2\ell+1)
\left(
\widehat{\varphi}_{\ell,j;N}^{\mathrm{ridge}}
-
\varphi_{\ell,j}
\right)\psi_\ell.
\end{equation}

%------------------------------------------------------------
\subsection{Sobolev regularity and quantitative truncation bias}
\label{subsec:sobolev_regularity}

To quantify the truncation bias, which Hilbert--Schmidt regularity alone leaves without a rate (Corollary~\ref{cor:functional_consistency}), we impose a Sobolev-type condition on the autoregressive operators.

For $s>0$ and $\eta>0$, define the Sobolev class
$\mathcal{F}_s(\eta)$ of operators $\Phi_j$ whose spectral coefficients satisfy
\begin{equation}
\label{eq:sobolev_condition_functional}
\sum_{\ell=0}^{\infty}
(2\ell+1)(1+\ell)^{2s}
\varphi_{\ell,j}^2
\leq \eta^2 .
\end{equation}
In the results below, a Sobolev assumption means that \eqref{eq:sobolev_condition_functional}
holds for every lag $i=1,\dots,p$ of the model, that is, $\Phi_i\in\mathcal F_s(\eta)$ for all $i$.

This condition is not needed for the model itself; it serves to control the truncation bias and to derive sharp rates.

Under \eqref{eq:sobolev_condition_functional} the squared Hilbert--Schmidt truncation bias is of order $L_N^{-2s}$:
\begin{align}
\sum_{\ell=L_N}^{\infty}
(2\ell+1)\varphi_{\ell,j}^2
&\leq
L_N^{-2s}
\sum_{\ell=L_N}^{\infty}
(2\ell+1)\ell^{2s}\varphi_{\ell,j}^2
\nonumber\\
&\leq
\eta^2L_N^{-2s}.
\label{eq:sobolev_tail_bound}
\end{align}

%------------------------------------------------------------
\subsection{Functional bias--variance decomposition}
\label{subsec:functional_bias_variance}

We combine the per-degree stochastic expansion with the spectral truncation. Taking the $j$-th coordinate of \eqref{eq:ridge_clt_decomposition} gives
\begin{equation}
\widehat{\varphi}_{\ell,j;N}^{\mathrm{ridge}}-\varphi_{\ell,j}
=
\frac{1}{\sqrt{N(2\ell+1)}}\,e_j^\prime
\Bigl(\widetilde U_{\ell;N}^{\tau}-B_{\ell;N}^{\mathrm{ridge}}+\mathcal R_{\ell;N}^{\mathrm{ridge}}\Bigr).
\end{equation}

The stochastic contribution therefore has squared Hilbert--Schmidt order
\begin{align}
\sum_{\ell=0}^{L_N-1}
(2\ell+1)
\frac{1}{N(2\ell+1)}
&=
\frac{L_N}{N}.
\label{eq:functional_variance_order}
\end{align}

Let
\begin{equation}
\mathsf b_N(L)=\sum_{\ell=0}^{L-1}(2\ell+1)\,r_{\ell,N}^2\,\|\boldsymbol\phi_\ell\|^2
\end{equation}
denote the accumulated squared ridge bias.

\begin{proposition}[Hilbert--Schmidt risk bound]
\label{prop:hs_risk}
Assume (A1)--(A5) and $N\ge M_0(p)$. There is a constant $C$, independent of $L$, $N$ and of the
penalties $\tau_\ell^{(N)}\ge0$, such that for every $L\ge1$
\begin{equation}
\label{eq:functional_risk_decomposition}
\mathbb{E}\left\|\widehat{\Phi}_{j,N}^{(L)}-\Phi_j\right\|_{\mathrm{HS}}^2
\le C\frac{L}{N}+C\,\mathsf b_N(L)+\sum_{\ell\ge L}(2\ell+1)\varphi_{\ell,j}^2 .
\end{equation}
If the Sobolev condition \eqref{eq:sobolev_condition_functional} holds for every lag
$i=1,\dots,p$, then $\mathsf b_N(L)\le p\eta^2\,\bar r_{N,s}(L)^2$ with
\[
\bar r_{N,s}(L)=\max_{\ell<L}r_{\ell,N}(1+\ell)^{-s}\le\bar r_N(L)=\max_{\ell<L}r_{\ell,N},
\]
and
\begin{equation}
\label{eq:functional_risk_sobolev}
\mathbb{E}\left\|\widehat{\Phi}_{j,N}^{(L)}-\Phi_j\right\|_{\mathrm{HS}}^2
\le C\Big(\frac{L}{N}+\bar r_{N,s}(L)^2+L^{-2s}\Big).
\end{equation}
\end{proposition}

\begin{proof}
By \eqref{eq:hs_functional_error}, the error of the $j$-th coordinate is at most that of the
vector $\widehat{\boldsymbol\phi}_{\ell;N}^{\mathrm{ridge}}$, so Lemma~\ref{lem:ridge_linearization},
\eqref{eq:ridge_mse}, gives $\mathbb E(\widehat\varphi_{\ell,j}-\varphi_{\ell,j})^2\le C/(N(2\ell+1))+Cr_{\ell,N}^2\|\boldsymbol\phi_\ell\|^2$.
Multiply by $2\ell+1$ and sum over $\ell<L$; the tail is \eqref{eq:sobolev_tail_bound}, and
$\mathsf b_N(L)=\sum_{\ell<L}(2\ell+1)(1+\ell)^{2s}\|\boldsymbol\phi_\ell\|^2\,r_{\ell,N}^2(1+\ell)^{-2s}\le p\eta^2\,\bar r_{N,s}(L)^2$, since $\sum_\ell(2\ell+1)(1+\ell)^{2s}\|\boldsymbol\phi_\ell\|^2\le p\eta^2$.
\end{proof}

The three terms are, respectively, the cumulative estimation variance, the accumulated
regularization bias, and the approximation error caused by spectral truncation. Note that the
ridge enters through $\bar r_{N,s}(L)^2$, where the Sobolev weight discounts the high degrees at which $r_{\ell,N}$ is largest, and not only through the requirement that it vanishes.

\begin{corollary}[Consistency under Hilbert--Schmidt regularity]
\label{cor:functional_consistency}
Assume (A1)--(A5) and $N\ge M_0(p)$, and let
\begin{equation}
L_N\longrightarrow\infty,
\qquad
\frac{L_N}{N}\longrightarrow0,
\qquad
\mathsf b_N(L_N)\longrightarrow0 .
\end{equation}
Then $\mathbb E\|\widehat{\Phi}_{j,N}^{(L_N)}-\Phi_j\|_{\mathrm{HS}}^2\to0$; in particular
\begin{equation}
\left\|\widehat{\Phi}_{j,N}^{(L_N)}-\Phi_j\right\|_{\mathrm{HS}}\overset{\mathbb P}{\longrightarrow}0
\quad\text{and, since }\|A\|_{\mathrm{op}}\le\|A\|_{\mathrm{HS}},\quad
\left\|\widehat{\Phi}_{j,N}^{(L_N)}-\Phi_j\right\|_{\mathrm{op}}\overset{\mathbb P}{\longrightarrow}0 .
\end{equation}
The condition $\mathsf b_N(L_N)\to0$ holds, for instance, whenever $\max_{\ell<L_N}r_{\ell,N}\to0$, since $\sum_\ell(2\ell+1)\|\boldsymbol\phi_\ell\|^2<\infty$.
\end{corollary}

\begin{proof}
The first two terms of \eqref{eq:functional_risk_decomposition} tend to zero by assumption, and the third because $\Phi_j$ is Hilbert--Schmidt: $\sum_{\ell\ge L}(2\ell+1)\varphi_{\ell,j}^2\to0$ as $L\to\infty$. No smoothness beyond Hilbert--Schmidt regularity is needed.
\end{proof}

%------------------------------------------------------------
\subsection{Ridge regimes on the functional scale}
\label{subsec:functional_ridge_regimes}

The role of ridge regularization must be distinguished from that of spectral truncation. Recall the effective ridge scale $r_{\ell,N}$ of Section~\ref{subsec:per_degree_regression}, so that $\Sigma_\ell^{\tau,N}=\Sigma_\ell+r_{\ell,N}I_p$. For the functional estimator the regimes are defined through the behavior of the ridge sequence uniformly over $0\le\ell<L_N$.

We distinguish three regimes.

\medskip
\noindent
\textit{Negligible ridge.}
If
\begin{equation}
\label{eq:functional_ridge_negligible}
\sup_{\ell<L_N}r_{\ell,N}\longrightarrow0,
\end{equation}
then
\[
\sup_{\ell<L_N}
\left\|
(\Sigma_\ell^{\tau,N})^{-1}
-
\Sigma_\ell^{-1}
\right\|_{\mathrm{op}}
\longrightarrow0.
\]
In this regime ridge has no effect on the leading asymptotic covariance.

Nevertheless, condition \eqref{eq:functional_ridge_negligible} alone does not imply that the ridge bias is negligible: $B_{\ell;N}^{\mathrm{ridge}}=(\Sigma_\ell^{\tau,N})^{-1}r_{\ell,N}\sqrt{N(2\ell+1)}\,\boldsymbol\phi_\ell$ carries the factor $\sqrt{N(2\ell+1)}$ of the central-limit scale.

For the functional estimator, a sufficient condition for the accumulated
ridge bias to be negligible in Hilbert--Schmidt norm is
\begin{equation}
\label{eq:functional_ridge_bias_negligible}
\sum_{\ell=0}^{L_N-1}
(2\ell+1)
\left(
r_{\ell,N}
e_j^\prime
(\Sigma_\ell^{\tau,N})^{-1}
\boldsymbol{\phi}_\ell
\right)^2
=
o\left(
\frac{L_N}{N}
\right).
\end{equation}

\medskip
\noindent
\textit{Critical ridge.}
If
\[
r_-\le r_{\ell,N}\le r_+
\qquad\text{for all }\ell<L_N,
\]
for some constants $0<r_-\le r_+<\infty$ not depending on $N$, then ridge remains present in the leading covariance $V_{\ell;N}^{\tau}$ of Proposition~\ref{prop:ridge_quantitative_clt}, which is therefore generally different from the unpenalized one.

In this regime the ridge bias must be retained in the centering unless an
additional condition such as \eqref{eq:functional_ridge_bias_negligible} is
satisfied.
At a fixed degree, $V_{\ell;N}^{\tau}$ is the covariance of the leading term only: when $r_{\ell,N}\|\boldsymbol\phi_\ell\|$ does not vanish, the remainder of Lemma~\ref{lem:ridge_linearization} contains a term of the same order, the product of the design fluctuation $D_{\ell;N}-\Sigma_\ell^{\tau,N}$ and the ridge bias $b_{\ell;N}^{\mathrm{ridge}}$, which changes the limiting covariance of the bias-centered estimator at that degree. In the functional limit of Theorem~\ref{thm:functional_clt} these terms are aggregated over $\ell<L_N$ and vanish under (A6), and the limiting covariance is governed by $V_{\ell;N}^{\tau}$.

\medskip
\noindent
\textit{Dominant ridge.}
If
\begin{equation}
\inf_{\ell<L_N}r_{\ell,N}\longrightarrow\infty,
\end{equation}
then
\[
\|(\Sigma_\ell^{\tau,N})^{-1}\|_{\mathrm{op}}
\lesssim r_{\ell,N}^{-1},
\]
and the stochastic component is strongly attenuated. The estimator is then
no longer on the ordinary least-squares asymptotic scale, while the ridge
bias becomes a first-order component. This regime is not covered by the functional central limit theorem below, which requires a bounded ridge scale, and is recorded to complete the regularization phase diagram.

%------------------------------------------------------------
\subsection{Joint asymptotics and the functional central limit scale}
\label{subsec:joint_functional_clt}

We next consider the joint regime $L_N\to\infty$. By \eqref{eq:functional_variance_order} the cumulative stochastic contribution has variance of order $L_N/N$, which identifies the natural functional normalization $\sqrt{N/L_N}$.

Put $\beta_{\ell,j;N}^{\mathrm{ridge}}=-r_{\ell,N}\,e_j^\prime(\Sigma_\ell^{\tau,N})^{-1}\boldsymbol\phi_\ell$ and $\mathcal B_{j,N}^{\mathrm{ridge}}=\sum_{\ell=0}^{L_N-1}\beta_{\ell,j;N}^{\mathrm{ridge}}\Pi_\ell$. The appropriate centered statistic is
\[
\mathcal T_{j,N}^{(L_N)}
=
\sqrt{\frac{N}{L_N}}
\left[
\widehat{\Phi}_{j,N}^{(L_N)}
-
\Phi_j^{(L_N)}
-
\mathcal B_{j,N}^{\mathrm{ridge}}
\right],
\]
or, in the kernel representation, with $\mathcal B_{j,N}^{\mathrm{ridge}}(z)=\sum_{\ell<L_N}\frac{2\ell+1}{4\pi}\beta_{\ell,j;N}^{\mathrm{ridge}}P_\ell(z)$ and $K_j^{(L_N)}$ the truncation of $K_j$,
\[
\mathcal T_{j,N}^{(L_N)}(z)
=
\sqrt{\frac{N}{L_N}}
\left[
\widehat K_{j,N}^{(L_N)}(z)
-
K_j^{(L_N)}(z)
-
\mathcal B_{j,N}^{\mathrm{ridge}}(z)
\right].
\]

We now make this precise. We do not attempt convergence in a Hilbert--Schmidt
or sup-norm topology, where the correct normalization is different and the
limit is not Gaussian in general; we establish instead the joint convergence of
finitely many weighted linear functionals of the estimation error, which
include pointwise evaluation of the reconstructed kernel at fixed points
$z\in(-1,1)$.

\paragraph{Test functionals.}
For a real sequence $g=(g_\ell)_{\ell\ge0}$ put
$\Psi_g=\sum_{\ell<L_N}g_\ell(2\ell+1)^{-1/2}\Pi_\ell$ and
\begin{equation}
\label{eq:functional_test_statistic}
\mathcal T_{j,N}(g)
=
\Big\langle \mathcal T_{j,N}^{(L_N)},\Psi_g\Big\rangle_{\mathrm{HS}}
=
\sqrt{\frac{N}{L_N}}\sum_{\ell=0}^{L_N-1}\sqrt{2\ell+1}\;g_\ell
\Big(\widehat\varphi^{\mathrm{ridge}}_{\ell,j;N}-\varphi_{\ell,j}-\beta^{\mathrm{ridge}}_{\ell,j;N}\Big),
\end{equation}
where the second equality follows from \eqref{eq:functional_hs_pairing}. We write
$L=L_N$ when no confusion is possible. Since
$\|\Psi_g\|_{\mathrm{HS}}^2=\sum_{\ell<L}g_\ell^2$, which is of order $L$ for the
sequences below, the factor $\sqrt{N/L}$ is of the same order as $\sqrt N/\|\Psi_g\|_{\mathrm{HS}}$, that is,
the parametric rate $\sqrt N$ for the $\mathrm{HS}$-normalized direction
$\Psi_g/\|\Psi_g\|_{\mathrm{HS}}$.

\begin{condition}[Test sequences]
\label{cond:test_sequences}
The weight sequence $g=(g_\ell)_{\ell\ge0}$ satisfies the following two requirements:
\textbf{(T1)} $\sup_{\ell}|g_\ell|\le G<\infty$, so that no degree carries a disproportionate weight, and
\textbf{(T2)} $\displaystyle\liminf_{L\to\infty}\frac1L\sum_{\ell<L}g_\ell^2\ge c_g>0$, so that the average energy of the weights, and hence the limit variance, stays bounded away from zero.
\end{condition}

Pointwise evaluation of the kernel at $z\in(-1,1)$ corresponds to $g_\ell=\sqrt{2\ell+1}\,P_\ell(z)/(4\pi)$, which satisfies (T1)--(T2) (Corollary~\ref{cor:pointwise_kernel_clt}).
The next condition controls the effect of the ridge penalty on the random-design remainder; it does not require the penalty to vanish.

\begin{condition}[Ridge level]
\label{cond:A6}
\textbf{(A6)} $N\ge M_0(p)$ and $L_N\to\infty$; the ridge scale is bounded, $\bar r:=\sup_N\sup_{\ell<L_N}r_{\ell,N}<\infty$; and the ridge-weighted size of the coefficients is negligible on the $\sqrt{L_N}$ scale,
\[
\frac1{\sqrt{L_N}}\sum_{\ell=0}^{L_N-1}r_{\ell,N}\,\|\boldsymbol\phi_\ell\|\longrightarrow0 .
\]
\end{condition}

Here $N\ge M_0(p)$ guarantees the inverse-moment bound of Lemma~\ref{lem:inverse_moment}, and the last requirement makes the random-design remainder negligible; it is implied by the Sobolev condition (Remark~\ref{rem:A6_sobolev}).

\begin{remark}
\label{rem:A6_sobolev}
If \eqref{eq:sobolev_condition_functional} holds for every $j=1,\dots,p$ with some
$s>0$, then by Cauchy--Schwarz
$\sum_\ell\|\boldsymbol\phi_\ell\|\le C_{s,p}\eta<\infty$, so the last requirement of (A6)
is implied by $\bar r<\infty$ and $L_N\to\infty$.
\end{remark}

\begin{lemma}[Variance of the linear part]
\label{lem:functional_variance}
Let $v_{\ell}=e_j'V^{\tau}_{\ell;N}e_j$. Under (A1)--(A5) and $\bar r<\infty$ there are
$0<c_V\le C_V<\infty$ such that $c_V\le v_\ell\le C_V$ for all $\ell<L_N$ and all $N$. Consequently,
for $g$ satisfying (T1)--(T2),
\[
\sigma_N^2(g)=\frac1{L}\sum_{\ell<L}g_\ell^2\,v_\ell
\in\big[c_Vc_g/2,\;C_VG^2\big]\quad\text{for $L$ large.}
\]
\end{lemma}

\begin{proof}
$V^\tau_{\ell;N}=(C_{\ell;Z}/C_\ell)S\Sigma_\ell S$ with $S=(\Sigma_\ell+r_{\ell,N}I_p)^{-1}$.
Use \eqref{eq:CZ_over_C_bounds}, $\lambda_{\min}(\Sigma_\ell)\ge c>0$ and
$\|\Sigma_\ell+rI_p\|_{\mathrm{op}}\le p+\bar r$.
\end{proof}

\begin{proposition}[Scalar functional CLT]
\label{prop:functional_clt_scalar}
Assume (A1), (A1bis), (A2)--(A6) and (T1)--(T2). Then there are $C$, depending only on $p$, $G$, $c_g$, $\bar r$ and the
constants in (A1)--(A5), and $N_0$, depending also on $g$, such that, for $N\ge N_0$,
\begin{equation}
d_{\mathrm W}\Big(\mathcal T_{j,N}(g),\mathcal N\big(0,\sigma_N^2(g)\big)\Big)
\le C\Big[\frac1{\sqrt N}+\frac1{\sqrt L}\sum_{\ell<L}r_{\ell,N}\|\boldsymbol\phi_\ell\|\Big].
\end{equation}
In particular the right-hand side tends to $0$ under (A6).
\end{proposition}

\begin{proof}
Decompose $\mathcal T_{j,N}(g)=\mathcal S_N+\mathcal E_N$, where
$\mathcal S_N=L^{-1/2}\sum_{\ell<L}g_\ell\,e_j'\widetilde U^\tau_{\ell;N}$ and
$\mathcal E_N=\sqrt{N/L}\sum_{\ell<L}\sqrt{2\ell+1}\,g_\ell\,\zeta_\ell$, with
$\zeta_\ell=\widehat\varphi_{\ell,j}-\varphi_{\ell,j}-\beta_{\ell,j}-(N(2\ell+1))^{-1/2}e_j'\widetilde U^\tau_{\ell;N}$.

\emph{Remainder.} By \eqref{eq:ridge_linearization} (applicable since $N(2\ell+1)\ge N\ge M_0(p)$),
$\mathbb E|\zeta_\ell|\le C\,(N(2\ell+1))^{-1}\big[1+r_{\ell,N}\sqrt{N(2\ell+1)}\|\boldsymbol\phi_\ell\|\big]$. Hence
\[
\mathbb E|\mathcal E_N|\le \frac{CG}{\sqrt{NL}}\sum_{\ell<L}(2\ell+1)^{-1/2}
+\frac{CG}{\sqrt L}\sum_{\ell<L}r_{\ell,N}\|\boldsymbol\phi_\ell\|
\le \frac{C'G}{\sqrt N}+\frac{CG}{\sqrt L}\sum_{\ell<L}r_{\ell,N}\|\boldsymbol\phi_\ell\|,
\]
using $\sum_{\ell<L}(2\ell+1)^{-1/2}\le C\sqrt L$.

\emph{Linear part.} $\mathcal S_N$ is centered and belongs to the second Wiener chaos of the Gaussian space
generated by the innovations. Here we need independence across degrees: it makes the scores of different degrees uncorrelated, so that $\operatorname{Var}(\mathcal S_N)$ is the sum of the per-degree variances, and makes their fourth cumulants add. By independence over $\ell$ (under (A1) and (A1bis) the coefficient processes $(a_{\ell,m}(t))_t$ for different $(\ell,m)$ are independent, hence so are the scores $\widetilde U^\tau_{\ell;N}$), its fourth cumulant is the sum of those of
the summands, and \eqref{eq:score_cumulant_tilde} gives
\[
\operatorname{Cum}_4(\mathcal S_N)=\frac1{L^2}\sum_{\ell<L}g_\ell^4\operatorname{Cum}_4(e_j'\widetilde U^\tau_{\ell;N})
\le\frac{CG^4}{L^2N}\sum_{\ell<L}\frac1{2\ell+1}\le\frac{C G^4(1+\log L)}{L^2N}.
\]
Since Lemma~\ref{lem:functional_variance} implies that $\operatorname{Var}(\mathcal S_N)=\sigma_N^2(g)\ge c_Vc_g/2$ for $N\ge N_0$ (recall that $L_N\to\infty$, and that $c_V$ depends on $\bar r$),
Lemma~\ref{lem:chaos_gauss}(i) gives
$d_{\mathrm W}(\mathcal S_N,\mathcal N(0,\sigma_N^2))\le C\sqrt{1+\log L}/(L\sqrt N)$.
Since $\sqrt{1+\log L}\le L$, the last bound is at most $C/\sqrt N$.
Finally, $d_{\mathrm W}(\mathcal S_N+\mathcal E_N,\mathcal N)\le d_{\mathrm W}(\mathcal S_N,\mathcal N)+\mathbb E|\mathcal E_N|$.
\end{proof}

\begin{theorem}[Finite-dimensional functional CLT]
\label{thm:functional_clt}
Let $(j_a,g^{(a)})_{a=1}^q$ be such that each $g^{(a)}$ satisfies (T1), assume (A1), (A1bis), (A2)--(A6), put
\[
\Gamma_N(a,b)=\frac1L\sum_{\ell<L}g^{(a)}_\ell g^{(b)}_\ell\,e_{j_a}'V^\tau_{\ell;N}e_{j_b},
\]
and assume $\liminf_N\lambda_{\min}(\Gamma_N)>0$.
Then there are $C_q$ and $N_0$ such that, for $N\ge N_0$, $\mathcal T_N=(\mathcal T_{j_a,N}(g^{(a)}))_{a\le q}$ satisfies
\[
d_{\mathrm W}\big(\mathcal T_N,\mathcal N_q(0,\Gamma_N)\big)
\le C_q\Big[\frac1{\sqrt N}+\frac1{\sqrt L}\sum_{\ell<L}r_{\ell,N}\|\boldsymbol\phi_\ell\|\Big]\longrightarrow0 .
\]
In particular, if $\Gamma_N\to\Gamma$, then $\mathcal T_N\Rightarrow\mathcal N_q(0,\Gamma)$.
\end{theorem}

\begin{proof}
Independence across degrees is needed again, this time for the covariance between different functionals: it makes $\operatorname{Cov}(\mathcal S^{(a)}_N,\mathcal S^{(b)}_N)$ equal to $\Gamma_N(a,b)$, with no terms coupling different degrees. The remainder is treated as in Proposition~\ref{prop:functional_clt_scalar}, componentwise, with
$\mathbb E\|\mathcal E_N\|\le\sum_a\mathbb E|\mathcal E_N^{(a)}|$. The linear parts
$\mathcal S^{(a)}_N$ belong to the second chaos, are covered by the same cumulant bound, and
$\|\Gamma_N^{-1}\|_{\mathrm{op}}\|\Gamma_N\|_{\mathrm{op}}^{1/2}\le C$ for $N\ge N_0$, with $C$ and $N_0$ depending on $\liminf_N\lambda_{\min}(\Gamma_N)$. Apply
Lemma~\ref{lem:chaos_gauss}(ii).
\end{proof}

\begin{corollary}[Pointwise kernel CLT]
\label{cor:pointwise_kernel_clt}
Assume (A1), (A1bis), (A2)--(A6), $\sup_{\ell<L_N}r_{\ell,N}\to0$, and (S) the Sobolev condition
\eqref{eq:sobolev_condition_functional} for all $j$ with some $s>1/2$. Let
$z_1,\dots,z_q\in(-1,1)$ be distinct, $z_a=\cos\theta_a$. Then, as $N\to\infty$ with
$\sqrt N\,L_N^{-s}\to0$ (that is, $L_N\gg N^{1/(2s)}$),
\[
\begin{gathered}
\sqrt{\frac N{L_N}}\Big(\widehat K^{(L_N)}_{j,N}(z_a)-K_j(z_a)-\mathcal B^{\mathrm{ridge}}_{j,N}(z_a)\Big)_{a\le q}
\Longrightarrow\mathcal N_q\big(0,\operatorname{diag}(\sigma^2(z_a))\big),
\\
\sigma^2(z)=\frac{1}{8\pi^3\sqrt{1-z^2}} .
\end{gathered}
\]
\end{corollary}

\begin{proof}
The explicit limit variance comes from Theorem~\ref{thm:functional_clt}, and therefore from (A1bis): with correlated degrees the limit covariance would contain cross-degree terms that do not vanish. Evaluation at $z$ is $\sum_\ell\frac{2\ell+1}{4\pi}P_\ell(z)(\cdot)_\ell$, i.e.
$g_\ell=\sqrt{2\ell+1}P_\ell(z)/(4\pi)$ in \eqref{eq:functional_test_statistic}. By the Szeg\H{o}
inequality $|P_\ell(\cos\theta)|\le\sqrt{2/(\pi\ell\sin\theta)}$, (T1) holds with
$G=G_\theta$; by the Szeg\H{o} asymptotics
$P_\ell(\cos\theta)=\sqrt{2/(\pi\ell\sin\theta)}\cos((\ell+\tfrac12)\theta-\tfrac\pi4)+O(\ell^{-3/2})$,
$g_\ell^2=\cos^2((\ell+\tfrac12)\theta-\tfrac\pi4)/(4\pi^3\sin\theta)+O(\ell^{-1})$, whose Ces\`aro mean is
$1/(8\pi^3\sin\theta)>0$, which is (T2). Products $g^{(a)}_\ell g^{(b)}_\ell$ for $\theta_a\ne\theta_b$ have
Ces\`aro mean $0$, since $\theta_a\pm\theta_b\notin2\pi\mathbb Z$. As $\ell\to\infty$,
$\boldsymbol\phi_\ell\to0$ by (S), hence $\Sigma_\ell\to I_p$ and $C_{\ell;Z}/C_\ell\to1$, and with
$\sup r\to0$ this gives $v_\ell\to1$ and $\Gamma_N\to\operatorname{diag}(\sigma^2(z_a))$.
Finally the truncation bias is, for each $z$, bounded by
$\sqrt{N/L}\,G_\theta\sum_{\ell\ge L}\sqrt{2\ell+1}|\varphi_{\ell,j}|\le C \eta\sqrt N L^{-s}\to0$,
by Cauchy--Schwarz and \eqref{eq:sobolev_condition_functional}.
\end{proof}

\begin{remark}[Role of the ridge bias]
\label{rem:ridge_bias_clt}
The centering $\mathcal B^{\mathrm{ridge}}_{j,N}$ cannot be dropped in general. Since
$\sum_\ell\sqrt{2\ell+1}\|\boldsymbol\phi_\ell\|<\infty$ under (S) with $s>1/2$,
$\sqrt{N/L}\,\langle\mathcal B^{\mathrm{ridge}}_{j,N},\Psi_g\rangle=O(\varrho_N\sqrt{N/L})$ with
$\varrho_N=\sup_{\ell<L}r_{\ell,N}$. The bias is negligible if $\varrho_N\sqrt{N/L}\to0$. For the usual choice
$\tau_\ell=\lambda(2\ell+1)/(4\pi)$ and, when $C_\ell=c_\alpha\ell^{-\alpha}$ for $\ell\ge1$ (the polynomial example after (A5)), one has $r_{\ell,N}=\lambda\ell^{\alpha}/(4\pi c_\alpha N)$ for $\ell\ge1$,
hence $\varrho_N\asymp L^{\alpha}/N$. By Cauchy--Schwarz and (S), for $s<\alpha+\tfrac12$,
\[
\sum_{1\le\ell<L}\sqrt{2\ell+1}\,r_{\ell,N}\|\boldsymbol\phi_\ell\|
\le\frac{\lambda\sqrt p\,\eta}{4\pi c_\alpha N}\Big(\sum_{\ell<L}(1+\ell)^{2(\alpha-s)}\Big)^{1/2}
\le\frac{C}{N}\,L^{\alpha-s+1/2},
\]
so that, with $g$ bounded, the bias contribution is $O\big(L^{\alpha-s}/\sqrt N\big)
=O\big((L^{\alpha}/N)\cdot\sqrt N\,L^{-s}\big)$ (the term $\ell=0$ is $O((NL)^{-1/2})$; for $s=\alpha+\tfrac12$ the same argument gives $O(\sqrt{\log L/(NL)})$, and for $s>\alpha+\tfrac12$ the whole bias is $O((NL)^{-1/2})$).
In particular, under the hypotheses of Corollary~\ref{cor:pointwise_kernel_clt}, that is $L^{\alpha}=o(N)$
(equivalently $\sup_{\ell<L}r_{\ell,N}\to0$) and $\sqrt N\,L_N^{-s}\to0$, the bias is negligible automatically.
Both requirements hold simultaneously if and only if $N^{1/(2s)}\ll L_N\ll N^{1/\alpha}$, a window that is
non-empty exactly when $s>\alpha/2$ (which, since $\alpha>2$, means $s>1$: a rather strong regularity, needed for the pointwise statement in the polynomial example).
More generally, if $\varrho_N\asymp\sqrt{L_N/N}$, the normalized
ridge bias is bounded but need not vanish. Under the remaining
hypotheses of Corollary~\ref{cor:pointwise_kernel_clt}, a shifted
Gaussian limit follows if
$\sqrt{N/L_N}\,\mathcal B^{\mathrm{ridge}}_{j,N}(z)\to b(z)\ne0$.
\end{remark}

\begin{remark}[Feasible inference]
\label{rem:feasible_inference}
The centering $\mathcal B^{\mathrm{ridge}}_{j,N}(z)$ in Corollary~\ref{cor:pointwise_kernel_clt} depends on the unknown coefficients, so the corollary as stated does not by itself give confidence intervals. Two routes are available.
\emph{(i) Negligible bias (undersmoothing).} When the ridge bias and the truncation bias are negligible, for instance when $\varrho_N\sqrt{N/L_N}\to0$ and $\sqrt N\,L_N^{-s}\to0$, or, in the polynomial example, throughout the window $N^{1/(2s)}\ll L_N\ll N^{1/\alpha}$ by the refined bound of Remark~\ref{rem:ridge_bias_clt}, the centering can be dropped, and since, under (A1bis), the limit variance $\sigma^2(z)=1/(8\pi^3\sqrt{1-z^2})$ is explicit and does not depend on any unknown parameter,
\[
\widehat K^{(L_N)}_{j,N}(z)\pm q_{1-\nu/2}\,\sigma(z)\sqrt{L_N/N}
\]
is an asymptotic confidence interval of level $1-\nu$ for $K_j(z)$, where $q_{1-\nu/2}$ is the standard Gaussian quantile. This is the same undersmoothing requirement as for the least squares estimator in~\cite{cm21}, and in this window the ridge estimator is asymptotically equivalent to least squares.
\emph{(ii) Plug-in bias correction.}
In the critical regime $\varrho_N\sqrt{N/L_N}\asymp1$,
one may consider replacing $\boldsymbol\phi_\ell$ by
$\widehat{\boldsymbol\phi}_\ell$ in the ridge bias, together
with the empirical shrinkage matrix
$\tau_\ell(X_{\ell;N}'X_{\ell;N}+\tau_\ell I_p)^{-1}$.
Heuristically, the coefficient substitution introduces an error
of order
\[
r_{\ell,N}\|\widehat{\boldsymbol\phi}_\ell-\boldsymbol\phi_\ell\|
=
O_{\mathbb P}\!\left(
r_{\ell,N}M^{-1/2}
+r_{\ell,N}^2\|\boldsymbol\phi_\ell\|
\right),
\qquad M=N(2\ell+1).
\]
The additional factor $r_{\ell,N}$ attenuates both contributions
when $\varrho_N\to0$, which holds in this regime provided
$L_N=o(N)$.
For the correction to preserve the functional Gaussian limit,
the accumulated plug-in error, including the empirical replacement
of the shrinkage matrix, must be negligible on the
$\sqrt{N/L_N}$ scale.
The numerical check in Section~\ref{subsec:num_clt}
is carried out in the regime~(i).
\end{remark}

%------------------------------------------------------------
\section{Risk bounds and minimax optimality}
\label{sec:risk_minimax}

This section turns from distributional results to estimation risk, with $L_N$ the truncation level of Section~\ref{sec:functional_clt} and the smoothness index $s$ prescribed.
We show that, over Sobolev-type classes of isotropic operators, the truncated ridge estimator with oracle truncation level $L_N\asymp N^{1/(2s+1)}$
attains the Hilbert--Schmidt rate $N^{-2s/(2s+1)}$, provided the effective ridge scale, discounted by the Sobolev weight, is of order $N^{-s/(2s+1)}$ or smaller (Section~\ref{subsec:oracle_truncation}), and we prove by an Assouad-type argument a matching lower bound over the same classes, so that the rate is minimax optimal (Section~\ref{subsec:minimax_optimality}); a remark translates the condition on the ridge scale into an
admissible penalty and explains why, at the minimax rate, ridge brings no first-order gain.
Section~\ref{subsec:oracle_inequalities} discusses unknown smoothness, and Section~\ref{subsec:functional_asymptotic_regimes} summarizes the asymptotic regimes of Sections~\ref{sec:functional_clt} and~\ref{sec:risk_minimax}.
The reduction to a diagonal Gaussian sequence model, and the corresponding Sobolev rates and Pinsker-type lower bounds, are classical (see~\cite{pinsker80,cavalier08,tsybakov09});
the Assouad technique follows~\cite{tsybakov09}, and minimax rates in functional linear regression are in~\cite{hall07}. For autoregressive operators on the sphere no minimax analysis was available:
the results of~\cite{cm21,cdv21} concern consistency, distributional limits and oracle inequalities for $\ell_1$ regularization.
Adaptation to unknown smoothness, via Lepski-type methods (see~\cite{goldenshluger11}), is not treated.

\subsection{Oracle truncation and the optimal upper rate}
\label{subsec:oracle_truncation}

We now quantify the bias--variance trade-off under the Sobolev condition.
In this subsection, and in the next, the supremum over $\mathcal F_s(\eta)$ is taken over all SPHAR$(p)$
models satisfying (A1)--(A5) with fixed constants and a fixed innovation spectrum $(C_{\ell;Z})_{\ell\ge0}$ (the lower bound is proved below under (A1bis)), and with $\Phi_i\in\mathcal F_s(\eta)$ for $i=1,\dots,p$.
The effective ridge scale $r_{\ell,N}$ depends on the model through $C_\ell$. Since $C_\ell\ge C_{\ell;Z}$, every model in the class satisfies $r_{\ell,N}\le r^\circ_{\ell,N}=\tau_\ell^{(N)}/(C_{\ell;Z}N(2\ell+1))$, a quantity that depends only on the penalty and on the fixed spectrum, and we put $\bar r^\circ_{N,s}(L)=\max_{\ell<L}r^\circ_{\ell,N}(1+\ell)^{-s}$.

\begin{theorem}[Upper bound]
\label{thm:upper_bound}
Let $N\ge M_0(p)$ and assume the ridge-bias condition
\begin{equation}
\label{eq:ridge_bias_condition}
\bar r^\circ_{N,s}(L_N)^2=O\!\left(\frac{L_N}{N}\right).
\end{equation}
Then
\begin{equation}
\label{eq:oracle_risk_bound}
\sup_{\Phi_j\in\mathcal F_s(\eta)}
\mathbb E
\left\|
\widehat{\Phi}_{j,N}^{(L_N)}-\Phi_j
\right\|_{\mathrm{HS}}^2
\lesssim
\frac{L_N}{N}
+
L_N^{-2s}.
\end{equation}
In particular, balancing the two terms, $L_N/N\asymp L_N^{-2s}$, that is,
\begin{equation}
\label{eq:optimal_truncation}
L_N\asymp N^{1/(2s+1)},
\end{equation}
under which \eqref{eq:ridge_bias_condition} reads $\bar r^\circ_{N,s}(L_N)=O(N^{-s/(2s+1)})$, gives
\begin{equation}
\label{eq:optimal_upper_rate}
\sup_{\Phi_j\in\mathcal F_s(\eta)}
\mathbb E
\left\|
\widehat{\Phi}_{j,N}^{(L_N)}-\Phi_j
\right\|_{\mathrm{HS}}^2
\lesssim
N^{-2s/(2s+1)}.
\end{equation}
\end{theorem}

\begin{proof}
Since $\bar r_{N,s}(L_N)\le\bar r^\circ_{N,s}(L_N)$ for every model in the class, \eqref{eq:ridge_bias_condition} bounds the ridge term of \eqref{eq:functional_risk_sobolev} uniformly; insert it there. The first term of \eqref{eq:oracle_risk_bound} increases with $L_N$ and the second decreases, which gives \eqref{eq:optimal_truncation}.
\end{proof}

The choice \eqref{eq:optimal_truncation} is an oracle choice, since it depends on the unknown smoothness $s$ (see Section~\ref{subsec:oracle_inequalities}); the bound \eqref{eq:oracle_risk_bound} holds for any $L_N$ satisfying \eqref{eq:ridge_bias_condition}.

%------------------------------------------------------------
\subsection{Minimax lower bound and optimality}
\label{subsec:minimax_optimality}

We now show that the rate obtained above cannot be improved uniformly over the Sobolev class: for any estimator $\widetilde{\Phi}_j$ of $\Phi_j$ based on the observed functional time series, consider the minimax Hilbert--Schmidt risk
\[
\mathfrak M_N(\mathcal F_s(\eta))
=
\inf_{\widetilde{\Phi}_j}
\sup_{\Phi_j\in\mathcal F_s(\eta)}
\mathbb E
\left\|
\widetilde{\Phi}_j-\Phi_j
\right\|_{\mathrm{HS}}^2.
\]

\begin{theorem}[Minimax lower bound]
\label{thm:functional_minimax_lower_bound}

Let $s>0$, $\eta>0$ and $j\in\{1,\dots,p\}$. Consider the submodel in which $\Phi_i=0$ for $i\ne j$, the
innovations are a Gaussian spherical white noise, that is (A1) and (A1bis) hold, and its spectrum $(C_{\ell;Z})_\ell$ is known. There exist $N_0=N_0(s,\eta,p)$ and
$c=c(s,\eta)>0$ such that, for all $N\ge N_0$,
\begin{equation}
\label{eq:minimax_lower_bound}
\inf_{\widetilde{\Phi}_j}
\sup_{\Phi_j\in\mathcal F_s(\eta)}
\mathbb{E}
\left\|
\widetilde{\Phi}_j-\Phi_j
\right\|_{\mathrm{HS}}^2
\geq
cN^{-2s/(2s+1)}.
\end{equation}
Since the submodel is contained in the full model, the same bound holds there.
\end{theorem}

\begin{proof}
\emph{(i) hypotheses.} Fix $c_0=1/8$ and put
$L=\lfloor(\eta^2N/c_0)^{1/(2s+1)}\rfloor$, so that $L\ge\frac12(\eta^2N/c_0)^{1/(2s+1)}$ for $N\ge N_0$. For
$\epsilon\in\{-1,1\}^L$ let
\[
\Phi_j^\epsilon=\sum_{\ell<L}\epsilon_\ell\vartheta_\ell\Pi_\ell,\qquad
\vartheta_\ell^2=\frac{c_0}{N(2\ell+1)},
\]
and $\Phi_i=0$ for $i\ne j$. Since $\vartheta_\ell^2\le c_0/N\le1/2$, each coefficient chain
$X_t=\epsilon_\ell\vartheta_\ell X_{t-j}+Z_t$ is stationary, with constants in (A1)--(A5) that can be chosen
independently of $N$ and $\epsilon$ (for $N$ large).

\emph{(ii) membership in $\mathcal F_s(\eta)$.}
$\sum_{\ell<L}(2\ell+1)(1+\ell)^{2s}\vartheta_\ell^2=\frac{c_0}N\sum_{\ell<L}(1+\ell)^{2s}\le\frac{c_0L^{2s+1}}N\le \eta^2$
by the choice of $L$.

\emph{(iii) Kullback--Leibler divergence.} Let $\epsilon,\epsilon'$ differ only in the coordinate $\ell_0$.
The chains for different $(\ell,m)$ are independent by (A1bis); this is where we need it, since it makes the Kullback--Leibler divergence depend on the degree $\ell_0$ alone, while with correlated blocks the data of other degrees would carry information on $\epsilon_{\ell_0}$. So only the $2\ell_0+1$ chains of degree $\ell_0$ matter.
Each splits into $j$ independent AR$(1)$ chains over the residue classes modulo $j$, with coefficient
$\pm\vartheta_{\ell_0}$ and the same stationary law $\mathcal N(0,C_{\ell_0;Z}/(1-\vartheta_{\ell_0}^2))$ for the initial value,
which does not depend on the sign. Hence the initial laws cancel in the likelihood ratio and, with $N+p-j$ transitions in total for each $m$ (the observations are $a_{\ell,m}(1),\ldots,a_{\ell,m}(N+p)$),
\[
\operatorname{KL}(\mathbb P_{\epsilon'}\|\mathbb P_\epsilon)
=(2\ell_0+1)(N+p-j)\frac{(2\vartheta_{\ell_0})^2}{2C_{\ell_0;Z}}\cdot\frac{C_{\ell_0;Z}}{1-\vartheta_{\ell_0}^2}
\le\frac{2c_0(1+p/N)}{1-\vartheta_{\ell_0}^2}\le\frac{5}{14}<\frac12 ,
\]
where we used $c_0=1/8$, $N\ge4p$ and $\vartheta_{\ell_0}^2\le c_0/N\le1/8$.

\emph{(iv) Assouad's argument.} Let $\widetilde\Phi$ be any estimator and
$\widetilde\varphi_\ell=\operatorname{tr}(\Pi_\ell\widetilde\Phi\Pi_\ell)/(2\ell+1)$. By orthogonality,
$\|\widetilde\Phi-\Phi^\epsilon\|_{\mathrm{HS}}^2\ge\sum_{\ell<L}(2\ell+1)(\widetilde\varphi_\ell-\epsilon_\ell\vartheta_\ell)^2
\ge\sum_{\ell<L}(2\ell+1)\vartheta_\ell^2\,\mathbf 1\{\widehat\epsilon_\ell\ne\epsilon_\ell\}$ with
$\widehat\epsilon_\ell=\operatorname{sign}(\widetilde\varphi_\ell)$. For fixed $\ell$, pair each $\epsilon$ with the
vector $\epsilon^{(\ell)}$ obtained by flipping the $\ell$-th coordinate: by Pinsker's inequality,
$\mathbb P_\epsilon(\widehat\epsilon_\ell\ne\epsilon_\ell)+\mathbb P_{\epsilon^{(\ell)}}(\widehat\epsilon_\ell\ne\epsilon^{(\ell)}_\ell)
\ge1-\sqrt{\operatorname{KL}/2}\ge\tfrac12$. Averaging over $\epsilon$,
\[
\max_\epsilon\mathbb E_\epsilon\|\widetilde\Phi-\Phi^\epsilon\|_{\mathrm{HS}}^2
\ge\frac14\sum_{\ell<L}(2\ell+1)\vartheta_\ell^2=\frac{c_0L}{4N}
\ge\frac{c_0}{8}\Big(\frac{\eta^2}{c_0}\Big)^{\frac1{2s+1}}N^{-\frac{2s}{2s+1}} ,
\]
which is \eqref{eq:minimax_lower_bound} with $c=\frac1{64}(8\eta^2)^{1/(2s+1)}$.
\end{proof}

\begin{corollary}[Minimax optimality]
\label{cor:functional_minimax_optimality}
Under the hypotheses of Theorem~\ref{thm:upper_bound} with $L_N\asymp N^{1/(2s+1)}$ (in which case \eqref{eq:ridge_bias_condition} reads $\bar r^\circ_{N,s}(L_N)=O(N^{-s/(2s+1)})$), the ridge-truncated estimator attains the rate of Theorem~\ref{thm:functional_minimax_lower_bound}:
\begin{equation}
\sup_{\Phi_j\in\mathcal F_s(\eta)}
\mathbb E
\left\|
\widehat{\Phi}_{j,N}^{(L_N)}-\Phi_j
\right\|_{\mathrm{HS}}^2
\asymp
N^{-2s/(2s+1)}.
\end{equation}
\end{corollary}

\begin{proof}
The upper bound is \eqref{eq:optimal_upper_rate}; the lower bound holds because the supremum risk of any estimator is at least the minimax risk \eqref{eq:minimax_lower_bound}, which holds on the submodel with independent blocks contained in the class. No lower bound is claimed for a fixed innovation law with dependence across degrees.
\end{proof}

\begin{remark}[Admissible penalty and role of the ridge]
\label{rem:admissible_lambda}
In the polynomial example after \textbf{(A5)}, take the fixed spectrum of Section~\ref{subsec:oracle_truncation} with $C_{\ell;Z}\asymp\ell^{-\alpha}$ (equivalently, by \eqref{eq:CZ_over_C_bounds}, $C_\ell\asymp\ell^{-\alpha}$ for every model in the class). Then $r^\circ_{\ell,N}\asymp\lambda_N\ell^{\alpha}/N$ for $\ell\ge1$, and
\[
\bar r^\circ_{N,s}(L)\asymp\frac{\lambda_N}{N}\max\bigl\{1,L^{\alpha-s}\bigr\}.
\]
At $L_N\asymp N^{1/(2s+1)}$, condition \eqref{eq:ridge_bias_condition} holds for every bounded $\lambda_N$ when $\alpha\le s$, and is equivalent to
\[
\lambda_N=O\bigl(N^{(2s+1-\alpha)/(2s+1)}\bigr)
\]
when $\alpha>s$. A fixed $\lambda$ is therefore admissible whenever $\alpha\le2s+1$, while for $\alpha>2s+1$ condition \eqref{eq:ridge_bias_condition} requires $\lambda_N\to0$. The Sobolev weight in $\bar r^\circ_{N,s}$ matters: the unweighted condition $\max_{\ell<L_N}r^\circ_{\ell,N}=O(N^{-s/(2s+1)})$ would require $\lambda_N\to0$ already for $\alpha>s+1$. Even in the admissible regime the ridge need not be negligible: for $\alpha=2s+1$ and fixed $\lambda$, $r_{\ell,N}$ stays of order one at the highest retained degrees, so that the estimator is not equivalent to least squares there, while it still attains the minimax rate. The minimax statement shows that ridge does not worsen the rate, not that it improves it. Its benefits, observed numerically in the finite-sample comparisons of Section~\ref{sec:numerical}, are not captured by the rate; a finite-sample statement valid for all $N$ when the ridge scale is bounded below is given in Proposition~\ref{prop:ridge_small_sample}.
\end{remark}

The lower bound also shows that the Sobolev condition is not merely technical: it defines the class over which the minimax statement is formulated, since Hilbert--Schmidt regularity alone gives consistency but no polynomial rate: for every $s>0$ the class $\mathcal F_s(\eta)$ lies in the Hilbert--Schmidt ball of radius $\eta$, and the exponent $2s/(2s+1)$ tends to zero as $s\to0$.

%------------------------------------------------------------
\subsection{Oracle inequalities and unknown smoothness}
\label{subsec:oracle_inequalities}

The optimal truncation level $L_N\asymp N^{1/(2s+1)}$ depends on the unknown smoothness index $s$, so a procedure that uses it is not adaptive across values of $s$ unless the truncation level or the regularization parameters are selected from the data.
For every $L$, Proposition~\ref{prop:hs_risk} gives $\sup_{\Phi_j\in\mathcal F_s(\eta)}\mathbb E\|\widehat{\Phi}_{j,N}^{(L)}-\Phi_j\|_{\mathrm{HS}}^2\lesssim L/N+\bar r^\circ_{N,s}(L)^2+L^{-2s}$; under \eqref{eq:ridge_bias_condition} the minimum over $L$ of $L/N+L^{-2s}$ is of order $N^{-2s/(2s+1)}$, attained at $L\asymp N^{1/(2s+1)}$. This is the oracle benchmark: the best bias--variance compromise available to a statistician who knows $s$, against which a data-driven choice of $L$ and of the penalty can be compared (a rule is adaptive if it attains the oracle rate simultaneously over a range of $s$ without knowing $s$). It is not an oracle inequality in the
technical sense, which would bound the risk of a \emph{data-driven} truncation level
$\widehat L$ by the best bound over $L$, up to constants. Proving such a statement requires a
separate analysis of the selection rule (for instance a Lepski-type (see~\cite{goldenshluger11}) or risk-estimation
scheme), which we do not carry out.

The Bayesian interpretation of ridge (Section~\ref{sec:bayesian_interpretation}) suggests
selecting the penalty by maximizing the marginal likelihood. We do \emph{not} prove that this
empirical Bayes rule is adaptive: its behavior is explored numerically in
Section~\ref{sec:numerical} only. Results of this type are available for Gaussian sequence
models with diagonal Gaussian priors, but transferring them to the present setting, where the
design is random and built from lagged observations, would require a separate analysis.

%------------------------------------------------------------
\subsection{Summary of the asymptotic regimes}
\label{subsec:functional_asymptotic_regimes}

The functional analysis is governed by three scales. The truncation level must satisfy $L_N\to\infty$ for consistency and $L_N/N\to0$ for the cumulative estimation error to vanish. Under Sobolev regularity of order $s$, the balance of $L_N/N$ and $L_N^{-2s}$ gives $L_N\asymp N^{1/(2s+1)}$ and the minimax rate $N^{-2s/(2s+1)}$. Ridge regularization enters through the effective scale $r_{\ell,N}$: for the risk the accumulated squared bias must satisfy $\mathsf b_N(L)=O(L/N)$, which under Sobolev regularity holds when $\bar r_{N,s}(L)^2=O(L/N)$, a condition in which the Sobolev weight discounts the high degrees, whereas for the distributional limit (Theorem~\ref{thm:functional_clt}) it is enough that $r_{\ell,N}$ stays bounded and that (A6) holds, since the linearized bias is subtracted explicitly, the design-times-bias terms vanish after aggregation, and the limiting covariance involves $(\Sigma_\ell+r_{\ell,N}I_p)^{-1}\Sigma_\ell(\Sigma_\ell+r_{\ell,N}I_p)^{-1}$. Finally, the functional central limit theorem lives on the scale $\sqrt{N/L_N}$ and, when centered at the true operator, requires undersmoothing, $\sqrt N\,L_N^{-s}\to0$, that is $L_N\gg N^{1/(2s)}$, which is incompatible with the risk-optimal choice $L_N\asymp N^{1/(2s+1)}$.

%------------------------------------------------------------
\section{Bayesian interpretation and empirical-Bayes selection}
\label{sec:bayesian_interpretation}

This section shows that the ridge estimator also admits a Bayesian interpretation, which gives a complementary reading of the degree-dependent
penalty and a route to data-driven tuning. Under a conjugate Gaussian prior on the spectral coefficients, with variance inversely proportional to the multiplicity $2\ell+1$ of the degree,
the ridge estimator is the posterior mean of the conditional likelihood of the autoregression (Proposition~\ref{prop:bayesian_ridge}), so that the factor $2\ell+1$ in the penalty reflects the dimension of the harmonic subspace.
Integrating out the coefficients yields an explicit marginal-likelihood criterion for the penalty, a one-dimensional optimization (Remark~\ref{rem:empirical_bayes_formula}).
We do not prove adaptivity of the resulting empirical-Bayes rule: its behavior is explored numerically in Section~\ref{sec:numerical} only, and the link with the frequentist analysis is heuristic.
The equivalence between ridge and a Gaussian prior is classical (see~\cite{hastie2009esl}); Bayesian inference for vector autoregressions is treated in~\cite{ghosh2019bayesianVAR}, and
related spectral Bayesian regression on the sphere is in~\cite{durastanti26}. The comparison with $\ell_1$ regularization in~\cite{cdv21} is discussed at the end of the section.

Fix $j\in\{1,\ldots,p\}$. Under isotropy, the operator $\Phi_j$ is completely
characterized by its spectral coefficients
$\{\varphi_{\ell,j}\}_{\ell\geq0}$. We consider the independent Gaussian prior
\begin{equation}
\label{eq:gaussian_prior}
\varphi_{\ell,j}
\sim
\mathcal N\left(
0,\,
\frac{4\pi\,C_{\ell;Z}}{\lambda_N(2\ell+1)}
\right),
\qquad \ell\geq0.
\end{equation}
The factor $(2\ell+1)^{-1}$ compensates for the multiplicity of the
$\ell$-th harmonic subspace, while the factor $C_{\ell;Z}$ calibrates the
prior to the noise level at degree $\ell$, so that the ratio of the noise
variance to the prior variance equals $\tau_\ell=\lambda_N(2\ell+1)/(4\pi)$
independently of $C_{\ell;Z}$.
On any finite truncation level $L_N$, this prior defines a proper Gaussian
distribution on the corresponding finite-dimensional operator. On the full operator it is
supported on Hilbert--Schmidt operators almost surely if and only if
$\sum_{\ell\ge0}C_{\ell;Z}<\infty$, since the prior expectation of
$\sum_\ell(2\ell+1)\varphi_{\ell,j}^2$ equals $(4\pi/\lambda_N)\sum_\ell C_{\ell;Z}$; this holds because
$\sum_\ell C_{\ell;Z}\le\mathbb E\|Z_t\|^2_{L^2(\mathbb S^2)}<\infty$ by \textbf{(A1)}.

The data at degree $\ell$ are not independent, since the regressors are lagged copies of the
response. We therefore work with the \emph{conditional likelihood} given the first $p$
observations, which factorizes into Gaussian transition densities and, as a function of
$\boldsymbol\phi_\ell$, coincides with the $\mathcal N(X_{\ell;N}\boldsymbol\phi_\ell,C_{\ell;Z}I)$ density
evaluated at $Y_{\ell;N}$ with $X_{\ell;N}$ held fixed. This ignores the stationary law of the initial
states and the stationarity constraint on $\boldsymbol\phi_\ell$, which the Gaussian prior does not
enforce. With this convention the correspondence is exact.

\begin{proposition}[Bayesian interpretation of ridge]
\label{prop:bayesian_ridge}
For every harmonic degree $\ell$, the posterior distribution of
$\boldsymbol{\phi}_\ell$ given the degree-$\ell$ observations, computed from the
conditional likelihood above, is Gaussian
with mean
\begin{equation}
\boldsymbol{\mu}_{\ell;\mathrm{post}}
=
\bigl(
X_{\ell;N}^\prime X_{\ell;N}
+
\tau_\ell I_p
\bigr)^{-1}
X_{\ell;N}^\prime Y_{\ell;N},
\qquad
\tau_\ell = \lambda_N\frac{2\ell+1}{4\pi},
\end{equation}
which coincides with the ridge estimator
$\widehat{\boldsymbol{\phi}}_{\ell;N}^{\mathrm{ridge}}$.
\end{proposition}

\begin{proof}
Stack the $N(2\ell+1)$ observations at degree $\ell$ into $Y_{\ell;N}$ and $X_{\ell;N}$ as in Section~\ref{subsec:per_degree_regression}.
Under \textbf{(A1)} and \textbf{(A2)} the conditional likelihood is
\begin{equation}
\label{eq:per_degree_likelihood}
p\bigl(Y_{\ell;N}\mid \boldsymbol{\phi}_\ell\bigr)
\propto
\exp\Bigl(-\frac{1}{2C_{\ell;Z}}\|Y_{\ell;N}-X_{\ell;N}\boldsymbol{\phi}_\ell\|^2\Bigr),
\end{equation}
and the prior~\eqref{eq:gaussian_prior}, applied to each coordinate of $\boldsymbol\phi_\ell$, has precision $\tau_\ell C_{\ell;Z}^{-1}I_p$.
By the standard Gaussian conjugate formula, the posterior is $\mathcal{N}_p(\boldsymbol{\mu}_{\ell;\mathrm{post}},\Lambda_{\ell;\mathrm{post}}^{-1})$ with precision
\begin{equation}
\Lambda_{\ell;\mathrm{post}}
=
\frac{X_{\ell;N}^\prime X_{\ell;N} + \tau_\ell I_p}{C_{\ell;Z}},
\end{equation}
and mean $\boldsymbol{\mu}_{\ell;\mathrm{post}}=\Lambda_{\ell;\mathrm{post}}^{-1}X_{\ell;N}^\prime Y_{\ell;N}/C_{\ell;Z}=\bigl(X_{\ell;N}^\prime X_{\ell;N}+\tau_\ell I_p\bigr)^{-1}X_{\ell;N}^\prime Y_{\ell;N}$,
which is the ridge estimator \eqref{eq:ridge_definition}.
\end{proof}

The Bayesian formulation is heuristically compatible with the frequentist bias--variance analysis above, but the prior encodes the degree-wise scale of the signal through $C_{\ell;Z}/(2\ell+1)$ and not the Sobolev index $s$, so no formal link with the minimax analysis is claimed. Within a fixed degree, the posterior mean-square error of the Gaussian posterior has the same variance-plus-shrinkage structure as the frequentist bound \eqref{eq:ridge_mse}; we do not develop posterior contraction rates. The Bayesian formulation gives an alternative reading of the same regularization--smoothness trade-off, without introducing a different scale.

Since $s$ is generally unknown, the hyperparameter $\lambda_N$ can be estimated from the marginal likelihood, giving the data-driven degree-dependent penalties $\widehat\tau_\ell=\widehat\lambda_N(2\ell+1)/(4\pi)$ (Remark~\ref{rem:empirical_bayes_formula}); we make no claim on the risk of the resulting estimator (see Section~\ref{subsec:oracle_inequalities}).

\begin{remark}[Marginal likelihood and empirical Bayes]
\label{rem:empirical_bayes_formula}
Under the Gaussian prior~\eqref{eq:gaussian_prior}, integrating
$\boldsymbol{\phi}_\ell$ out of the conditional likelihood \eqref{eq:per_degree_likelihood}, with
$X_{\ell;N}$ treated as fixed, gives the pseudo-marginal law
\[
Y_{\ell;N}
\sim
\mathcal{N}\!\left(
 \boldsymbol{0},\;
 C_{\ell;Z}\bigl(I_{n_\ell}
 +
 \tau_\ell^{-1}\,X_{\ell;N}\,X_{\ell;N}^\prime\bigr)
\right),
\qquad
\tau_\ell = \lambda_N\,\frac{2\ell+1}{4\pi},
\]
where $n_\ell=N(2\ell+1)$ is the dimension of $Y_{\ell;N}$, that is, the effective sample size denoted by $M$ in Sections~\ref{sec:ridge_regression} and~\ref{sec:functional_clt}. This is an evidence for the conditional model, not the true marginal
law of the data, because $X_{\ell;N}$ depends on $Y_{\ell;N}$; moreover, if blocks of different degrees are dependent, the sum over degrees below is a composite criterion, which is the sum of the exact per-degree evidences under (A1bis). Summing the log-evidences over the
retained degrees gives the empirical Bayes criterion
\begin{equation}
\label{eq:EB_criterion}
\widehat{\lambda}_N^{\,\mathrm{EB}}
=
\operatorname*{argmax}_{\lambda_N>0}
\sum_{\ell=0}^{L_N-1}
\log \mathfrak{n}_{n_\ell}\!\left(
 Y_{\ell;N};\,
 C_{\ell;Z}\bigl(I_{n_\ell}
 +
 \tau_\ell(\lambda_N)^{-1}\,X_{\ell;N}\,X_{\ell;N}^\prime\bigr)
\right),
\end{equation}
where $\mathfrak{n}_{n}(\cdot\,;\Sigma)$ denotes the centered Gaussian density on $\mathbb R^{n}$ with covariance
$\Sigma$. This is a one-dimensional optimization in $\lambda_N$.
The noise level $C_{\ell;Z}$ is not known in practice. It can be profiled out degree by degree:
for fixed $\lambda_N$ the maximizer of the log-evidence in $C_{\ell;Z}$ is
$\widehat C_{\ell;Z}(\lambda_N)=Q_\ell(\lambda_N)/n_\ell$, where
\begin{align*}
Q_\ell(\lambda_N)&=Y_{\ell;N}^\prime\bigl(I_{n_\ell}+\tau_\ell^{-1}X_{\ell;N}X_{\ell;N}^\prime\bigr)^{-1}Y_{\ell;N}\\
&=\|Y_{\ell;N}\|^2-Y_{\ell;N}^\prime X_{\ell;N}\bigl(X_{\ell;N}^\prime X_{\ell;N}+\tau_\ell I_p\bigr)^{-1}X_{\ell;N}^\prime Y_{\ell;N},
\end{align*}
and, up to terms not depending on $\lambda_N$, the criterion becomes
\[
\widehat{\lambda}_N^{\,\mathrm{EB}}
=\operatorname*{argmin}_{\lambda_N>0}\sum_{\ell=0}^{L_N-1}
\Bigl\{\tfrac12\log\det\bigl(I_p+\tau_\ell^{-1}X_{\ell;N}^\prime X_{\ell;N}\bigr)
+\tfrac{n_\ell}{2}\log Q_\ell(\lambda_N)\Bigr\}.
\]
Alternatively, $C_{\ell;Z}$ can be replaced in \eqref{eq:EB_criterion} by a consistent estimate, for
instance the residual variance of the unpenalized fit. Here the Woodbury identity reduces the
log-determinant and the quadratic form to quantities of size $p\times p$, so the criterion and its
gradient are inexpensive for each $\ell$. In the numerical experiments of
Section~\ref{subsec:num_data_driven}, $C_{\ell;Z}$ is set to its true value.
\end{remark}

\begin{remark}[Ridge versus $\ell_1$ regularization]
\label{rem:ridge_lasso}
An $\ell_1$ alternative, as considered in \cite{cdv21}, leads to
coordinatewise sparsity rather than the uniform quadratic shrinkage induced
by ridge. In the present isotropic setting, ridge is particularly natural
because it treats the $2\ell+1$ modes associated with a given harmonic degree
uniformly and hence preserves the geometry of the harmonic decomposition.
The degree-dependent scaling of the ridge penalty is further justified by
the Bayesian representation \eqref{eq:gaussian_prior}. By contrast, an
$\ell_1$ penalty requires a more delicate calibration across harmonic
degrees to account for their increasing multiplicity. We therefore focus on
ridge regularization here, while the comparison with sparse alternatives is
left to the existing literature and to future work.
\end{remark}

\section{Numerical experiments}
\label{sec:numerical}

We provide a small set of numerical experiments illustrating the main phenomena of the theory; they are illustrations, not proofs, and their limits are stated where they arise.
All experiments use synthetic SPHAR$(1)$ data generated in the harmonic domain, so that the isotropic decomposition is exact (with Gaussian spherical white noise innovations, (A1) and (A1bis), except in Section~\ref{subsec:num_gaussianity}), and report Monte Carlo averages over independent replications unless otherwise stated.
Section~\ref{subsec:num_fixed_degree} shows that the per-degree error depends on the effective sample size $N(2\ell+1)$, with the predicted slope.
Section~\ref{subsec:num_functional_reconstruction} reports the Hilbert--Schmidt risk of the truncated estimator against the Sobolev rate, with an oracle chosen on the Monte Carlo mean risk;
the empirical slopes are flatter than the theoretical ones because the selected truncation levels are small.
Section~\ref{subsec:num_clt} checks the Gaussian limit and the variance of the pointwise kernel estimator; the experiment is consistent with them but cannot resolve the convergence rate.
Section~\ref{subsec:num_data_driven} illustrates the bias--variance trade-off in the penalty, the empirical-Bayes selector against an oracle, the Bayesian interpretation, and finite-sample comparisons with least squares and with $\ell_1$ regularization.
Section~\ref{subsec:num_gaussianity} illustrates why Gaussianity within each degree cannot simply be dropped.
Numerical evidence for Gaussian limits and Wasserstein distances in the least squares case is in~\cite{cm21}; the $\ell_1$-regularized estimator is studied in~\cite{cdv21}.

%------------------------------------------------------------
\subsection{Fixed-degree estimation}
\label{subsec:num_fixed_degree}

\begin{figure}[htbp]
\centering
\includegraphics[width=0.7\textwidth]{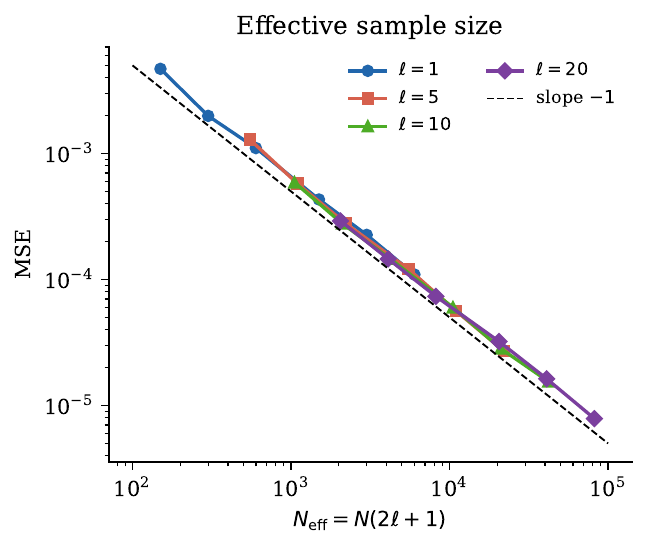}
\caption{Empirical mean squared error at fixed harmonic degrees as a function
of the effective sample size $N(2\ell+1)$.}
\label{fig:fixed_degree_mse}
\end{figure}

We first consider estimation at a fixed harmonic degree $\ell$, where the $2\ell+1$ modes are independent temporal replicates of the same scalar autoregression, so that the estimation error decreases with the effective sample size $N(2\ell+1)$. We take $\ell\in\{1,5,10,20\}$, $N\in\{50,100,200,500,1000,2000\}$, $\varphi_\ell=0.6$, $C_{\ell;Z}=1$, $\lambda_N=0.05$ and $N_{\mathrm{rep}}=1000$. Figure~\ref{fig:fixed_degree_mse} reports the empirical mean squared error as a function of the effective sample size; the curves for different degrees exhibit the expected common scaling, illustrating the role of harmonic multiplicity in the fixed-degree asymptotics.

%------------------------------------------------------------
\subsection{Functional reconstruction and truncation}
\label{subsec:num_functional_reconstruction}

\begin{figure}[htbp]
\centering
\includegraphics[width=0.7\textwidth]{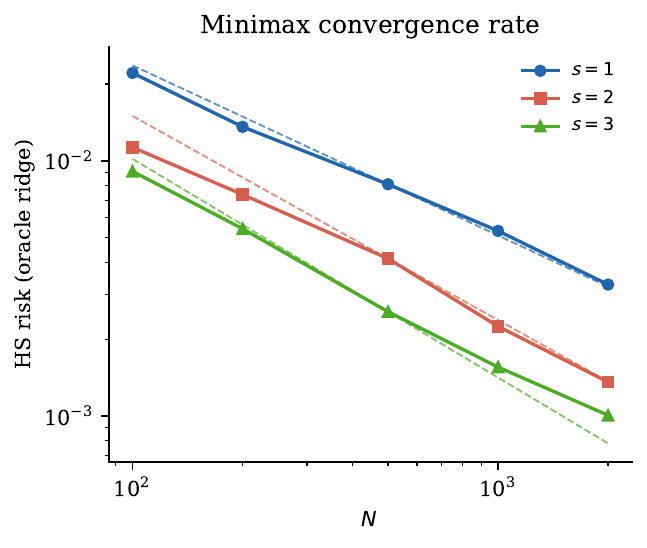}
\caption{Empirical Hilbert--Schmidt risk of the reconstructed autoregressive
operator as a function of the sample size. The dashed lines, in the colour of each $s$, show
the theoretical Sobolev rate $N^{-2s/(2s+1)}$.}
\label{fig:minimax_rate}
\end{figure}

We next reconstruct the autoregressive operator by combining the degree-wise estimators up to a truncation level $L_N$. Figure~\ref{fig:minimax_rate} reports the empirical Hilbert--Schmidt risk for increasing sample sizes, together with the theoretical Sobolev rate $N^{-2s/(2s+1)}$.
The true operator has Sobolev regularity just below $s+0.1$ (it belongs to $\mathcal F_{s^\prime}(\eta_{s^\prime})$ for every $s^\prime<s+0.1$, with a radius $\eta_{s^\prime}$ that diverges as $s^\prime\to s+0.1$), namely
$\varphi_\ell=0.3(1+\ell)^{-(s+0.6)}(2\ell+1)^{-1/2}$, with infinitely many nonzero degrees; the estimator is truncated at a level $L$
and the risk includes the exact truncation bias. The oracle chooses, for each pair $(s,N)$, the pair $(L,\lambda_N)$ minimizing the Monte Carlo mean of the
risk over $N_{\mathrm{rep}}=1000$ replications (a deterministic choice, so that it does not exploit the truth on each dataset; the
grid for $\lambda_N$ is $\{10^{-3},\ldots,10^{6}\}$ with $40$ points).
In the experiments of this subsection and the next, the innovation
spectrum equals one at every simulated degree. These finite collections
of observations can be embedded in a single model satisfying (A5),
for example by taking
\[
C_{\ell;Z}=
\begin{cases}
1, & 0\le\ell<45,\\
\bigl(45/(1+\ell)\bigr)^3, & \ell\ge45.
\end{cases}
\]
All simulated degrees lie below 45, so this completion leaves their
joint distribution unchanged. On the simulated range,
$1\le C_\ell=(1-\varphi_\ell^2)^{-1}\le1.10$, and
$r_{\ell,N}=\lambda_N/(4\pi C_\ell N)$ is within $10\%$
of $\lambda_N/(4\pi N)$.

The selected truncation level is small: it grows from $2$ to $5$ for $s=1$ and stays between $1$ and $2$ for $s=2$ and $s=3$ over $N\in\{100,\ldots,2000\}$, which is why the empirical decay is somewhat flatter than the predicted rate: the asymptotic regime is not reached at such small truncation levels. The empirical log-slopes (least squares in log-log scale) are $-0.62$ ($s=1$), $-0.71$ ($s=2$) and $-0.74$ ($s=3$), against the theoretical $-2/3$, $-4/5$ and $-6/7$ (Table~\ref{tab:hs_risk}). For comparison, an oracle that selects $(L,\lambda_N)$ separately on each simulated dataset gives smaller risks (for instance $0.00056$ against $0.00101$ at $s=3$, $N=2000$) and slopes $-0.56$, $-0.68$, $-0.79$, but it is not an estimator and is therefore not used in the table.

\begin{table}[ht]
\centering
\caption{Empirical Hilbert--Schmidt risk of the oracle ridge estimator
($N_{\mathrm{rep}}=1000$ replications, $\varphi_\ell$ as in the text, $p=1$; $(L,\lambda_N)$ minimizes the Monte Carlo mean risk).}
\label{tab:hs_risk}
\begin{tabular}{lrrrrr}
\toprule
Smoothness & $N=100$ & $N=200$ & $N=500$ & $N=1000$ & $N=2000$ \\
\midrule
$s=1$ (rate $N^{-2/3}$) & 0.02212 & 0.01360 & 0.00810 & 0.00532 & 0.00328 \\
$s=2$ (rate $N^{-4/5}$) & 0.01130 & 0.00738 & 0.00414 & 0.00225 & 0.00136 \\
$s=3$ (rate $N^{-6/7}$) & 0.00910 & 0.00542 & 0.00256 & 0.00156 & 0.00101 \\
\bottomrule
\end{tabular}
\end{table}

%------------------------------------------------------------
\subsection{Pointwise kernel central limit theorem}
\label{subsec:num_clt}

We illustrate the pointwise Gaussian approximation underlying
Corollary~\ref{cor:pointwise_kernel_clt} at the simulated resolutions.
We take $p=1$, $s=3$, with $\varphi_\ell$ as in
Section~\ref{subsec:num_functional_reconstruction}, $\lambda_N=1$,
$L_N=\lceil\sqrt N\rceil$ for the reported sample sizes, and
$N_{\mathrm{rep}}=1000$ replications.
All retained degrees lie in the flat part of the innovation spectrum,
where $r_{\ell,N}\le1/(4\pi N)$.
The simulations assess the Gaussian approximation over this finite
range; the choice $L_N=\lceil\sqrt N\rceil$ is not asserted to satisfy
the corollary's assumptions asymptotically for the completed spectrum.
For $z\in\{0,0.5\}$ we compute
$T_N(z)=\sqrt{N/L_N}\,(\widehat K^{(L_N)}(z)-K^{(L_N)}(z))$, which is centered at the truncated true kernel, and compare its
law with $\mathcal N(0,\sigma^2(z))$, $\sigma^2(z)=1/(8\pi^3\sqrt{1-z^2})$. Table~\ref{tab:clt} reports the ratio between the
empirical variance and $\sigma^2(z)$, and the Wasserstein distance $d_{\mathrm W}$ between the empirical law and
$\mathcal N(0,\sigma^2(z))$, computed through the quantile coupling. Since $d_{\mathrm W}$ is estimated from a finite sample, we also report its Monte Carlo floor, the average
distance obtained from $N_{\mathrm{rep}}$ exact Gaussian samples.

\begin{figure}[htbp]
\centering
\includegraphics[width=0.95\textwidth]{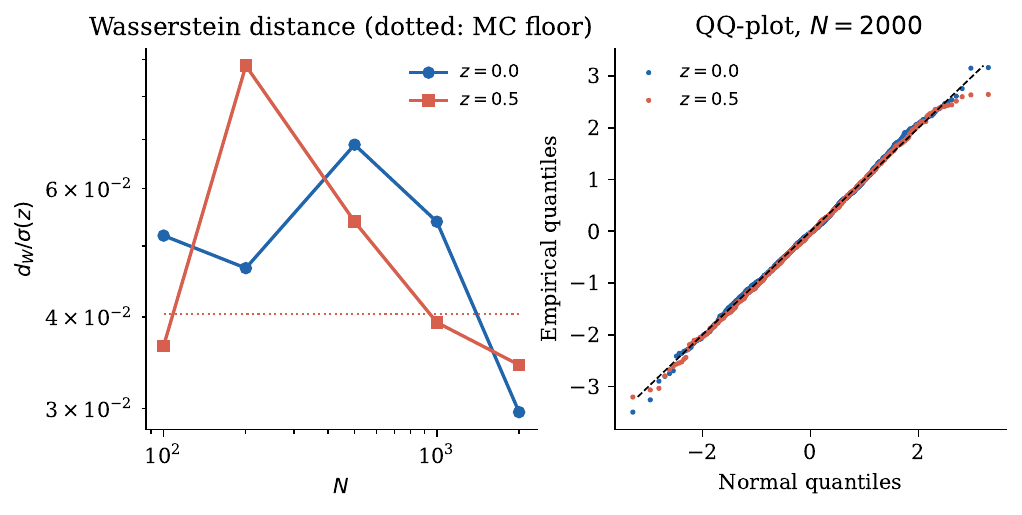}
\caption{Pointwise kernel CLT. Left: $d_{\mathrm W}/\sigma(z)$ against $N$ (dotted: Monte Carlo floor). Right: QQ-plot of $T_N(z)/\sigma(z)$ against standard normal quantiles at $N=2000$.}
\label{fig:clt}
\end{figure}

The empirical variance is close to $\sigma^2(z)$, with ratios between $0.92$ and $1.08$, and the standardized mean lies between $-0.084$ and $0.033$, against a Monte Carlo standard error of about $0.03$. The distances $d_{\mathrm W}$ are between $0.73$ and $2.14$ times the Monte Carlo floor (Table~\ref{tab:clt}); the largest ratio, at $N=200$, $z=0.5$, goes with the largest standardized mean ($-0.084$, about $2.7$ standard errors), and there is no trend in $N$. With this number of replications the experiment is therefore consistent with the Gaussian limit and the variance $\sigma^2(z)$, but it cannot resolve the rate of convergence in $N$; the QQ-plot in Figure~\ref{fig:clt} shows no visible departure from normality at $N=2000$.

\begin{table}[ht]
\centering
\caption{Pointwise kernel CLT: variance ratio $\mathrm{Var}(T_N(z))/\sigma^2(z)$, Wasserstein distance $d_{\mathrm W}$ to $\mathcal N(0,\sigma^2(z))$, Monte Carlo floor of $d_{\mathrm W}$ for exact Gaussian samples, and standardized mean ($N_{\mathrm{rep}}=1000$, $L_N=\lceil\sqrt N\rceil$, $s=3$, $\lambda_N=1$, $p=1$).}
\label{tab:clt}
\begin{tabular}{rrrrrrr}
\toprule
$N$ & $L_N$ & $z$ & Var ratio & $d_{\mathrm W}$ & floor & mean$/\sigma$ \\
\midrule
100 & 10 & 0.0 & 0.922 & 0.0033 & 0.0026 & $-0.031$ \\
100 & 10 & 0.5 & 1.017 & 0.0025 & 0.0028 & $-0.033$ \\
200 & 15 & 0.0 & 1.077 & 0.0030 & 0.0026 & $-0.027$ \\
200 & 15 & 0.5 & 0.997 & 0.0060 & 0.0028 & $-0.084$ \\
500 & 23 & 0.0 & 1.054 & 0.0044 & 0.0026 & $-0.068$ \\
500 & 23 & 0.5 & 1.043 & 0.0037 & 0.0028 & $-0.052$ \\
1000 & 32 & 0.0 & 0.935 & 0.0034 & 0.0026 & $-0.050$ \\
1000 & 32 & 0.5 & 0.973 & 0.0027 & 0.0028 & 0.033 \\
2000 & 45 & 0.0 & 1.025 & 0.0019 & 0.0026 & $-0.006$ \\
2000 & 45 & 0.5 & 1.031 & 0.0023 & 0.0028 & $-0.027$ \\
\bottomrule
\end{tabular}
\end{table}

%------------------------------------------------------------
\subsection{Regularization and data-driven selection}
\label{subsec:num_data_driven}

We illustrate the effect of the regularization parameter $\lambda_N$ and
the connection with the Bayesian interpretation of
Section~\ref{sec:bayesian_interpretation}.

\begin{figure}[htbp]
\centering
\includegraphics[width=0.72\textwidth]{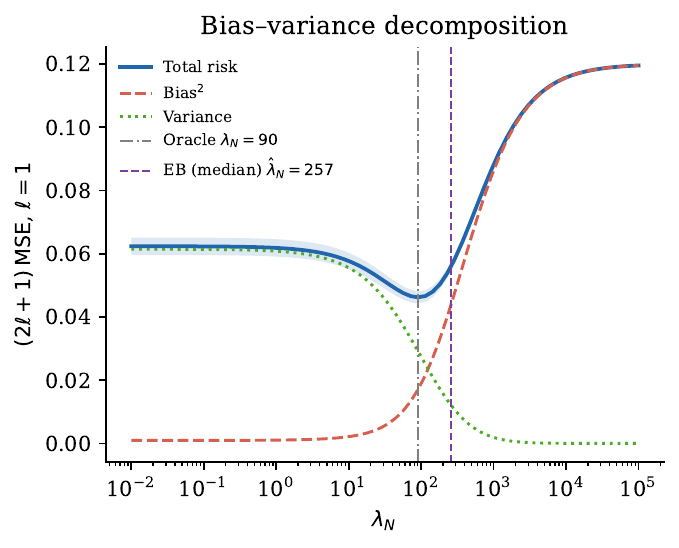}
\caption{Bias--variance decomposition of the Hilbert--Schmidt risk at
degree $\ell=1$ as a function of the regularization parameter $\lambda_N$
($\varphi=0.2$, $N=15$, $N_{\mathrm{rep}}=1000$ replications). The shaded band is $\pm 1$ Monte Carlo
standard error around the total risk. Vertical lines: oracle minimum
(gray, dash-dot) and median empirical Bayes selector (purple, dashed).}
\label{fig:bias_variance}
\end{figure}

\paragraph{Bias--variance decomposition.}
Figure~\ref{fig:bias_variance} decomposes the Hilbert--Schmidt risk at a
fixed harmonic degree into its squared bias and variance components, as
$\lambda_N$ varies. Increasing $\lambda_N$ shrinks the estimator towards zero, which
reduces variance at the cost of a growing bias, and the total risk is U-shaped. We use a
small-sample, weak-signal setting ($\ell=1$, $\varphi=0.2$, $N=15$): with many observations
the variance is almost insensitive to $\lambda_N$ over the relevant range and the gain from
ridge is negligible. The gray line marks the oracle minimum of the total risk
($\lambda_N\approx91$); the purple line is the median, over the $N_{\mathrm{rep}}$ simulated datasets, of the
empirical Bayes selector ($\approx257$) of Remark~\ref{rem:empirical_bayes_formula} computed from the
marginal-likelihood criterion~\eqref{eq:EB_criterion} with the true noise level. On about
$37\%$ of the datasets the evidence is maximized at the upper bound of the search interval, that is, it
selects full shrinkage to zero. The two selectors are of the same order of magnitude.

\begin{figure}[htbp]
\centering
\includegraphics[width=0.68\textwidth]{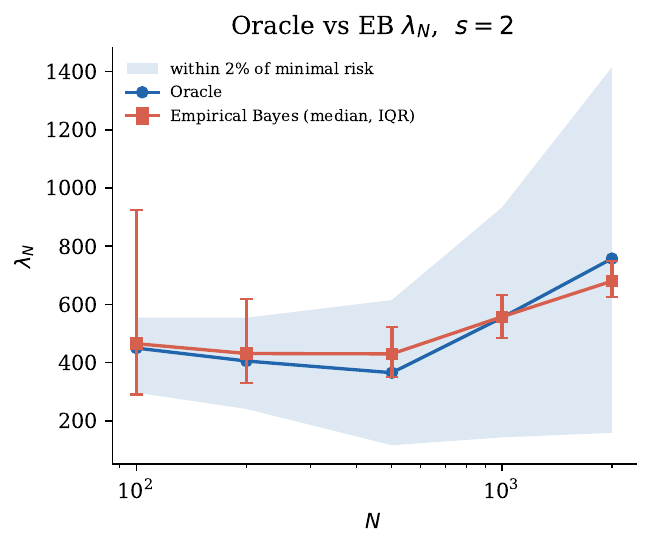}
\caption{Oracle (minimizer of the Monte Carlo mean risk; shaded: values within $2\%$ of the minimal risk) and empirical Bayes selector (median and interquartile range) of $\lambda_N$ as a function of the sample size $N$ ($s=2$, $N_{\mathrm{rep}}=500$ replications).}
\label{fig:empirical_bayes}
\end{figure}

\paragraph{Oracle versus empirical Bayes selection.}
Figure~\ref{fig:empirical_bayes} compares the empirical Bayes selector with an oracle as the sample size grows. The oracle is the minimizer, over a grid of $200$ values of $\lambda_N$ in $[10^{-3},10^{6}]$, of the Monte Carlo mean Hilbert--Schmidt risk, a deterministic choice as in Section~\ref{subsec:num_functional_reconstruction}; the shaded region contains the values of $\lambda_N$ whose mean risk is within $2\%$ of the minimum, and the bars are the interquartile range of the selector. The risk is flat over a wide range of $\lambda_N$, and the median of the selector lies in this region and close to the oracle for every $N$. The minimizer of the risk on each simulated dataset would be a poor benchmark: it is very unstable, with an interquartile range spanning several orders of magnitude, because on a single dataset the risk is often smallest at almost no penalty. This is a numerical illustration of the heuristic of
Section~\ref{sec:bayesian_interpretation}, not a confirmation of a theoretical result.

\begin{figure}[htbp]
\centering
\includegraphics[width=\textwidth]{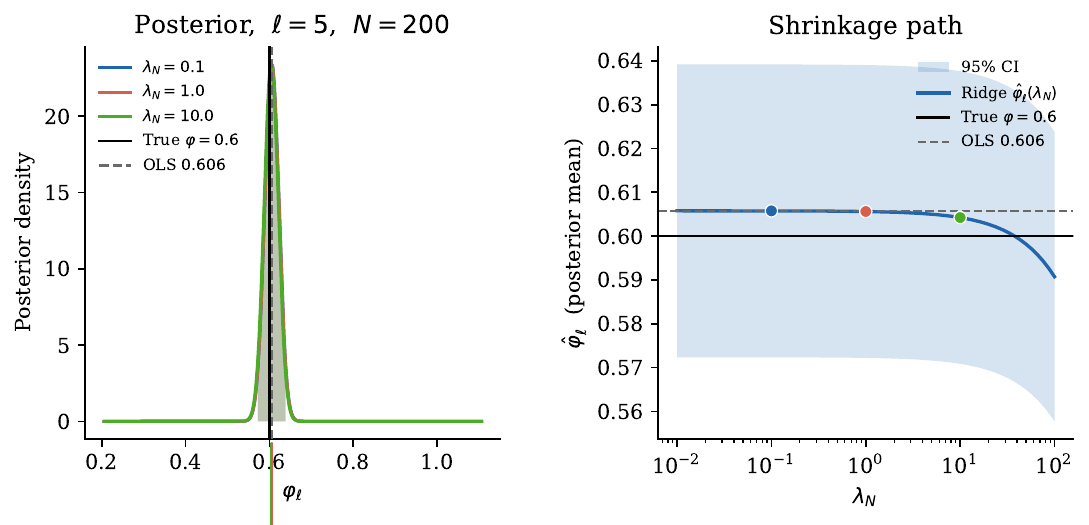}
\caption{Illustration of the Bayesian interpretation (Proposition~\ref{prop:bayesian_ridge})
at degree $\ell=5$, $N=200$. \emph{Left}: posterior densities under three
values of $\lambda_N$; shaded areas are $95\%$ credible bands; ticks on the
$x$-axis mark the corresponding ridge estimates (posterior means). Vertical
lines: true value $\varphi=0.6$ (black) and OLS estimate (gray dashed).
\emph{Right}: shrinkage path and $95\%$ posterior credible band as functions
of $\lambda_N$; colored dots correspond to the three $\lambda_N$ values in
the left panel.}
\label{fig:bayes_equivalence}
\end{figure}

\paragraph{Bayesian interpretation.}
Figure~\ref{fig:bayes_equivalence} illustrates Proposition~\ref{prop:bayesian_ridge}: at degree $\ell=5$, the exact posterior of $\varphi_\ell$ under the Gaussian prior~\eqref{eq:gaussian_prior} moves only slightly towards zero over the displayed values of $\lambda_N$ (the shrinkage becomes visible only for $\lambda_N\approx100$), its mean coincides with the ridge estimate, and the shrinkage path interpolates between the OLS estimate ($\lambda_N\to0$) and zero ($\lambda_N\to\infty$).

\begin{figure}[htbp]
\centering
\includegraphics[width=0.68\textwidth]{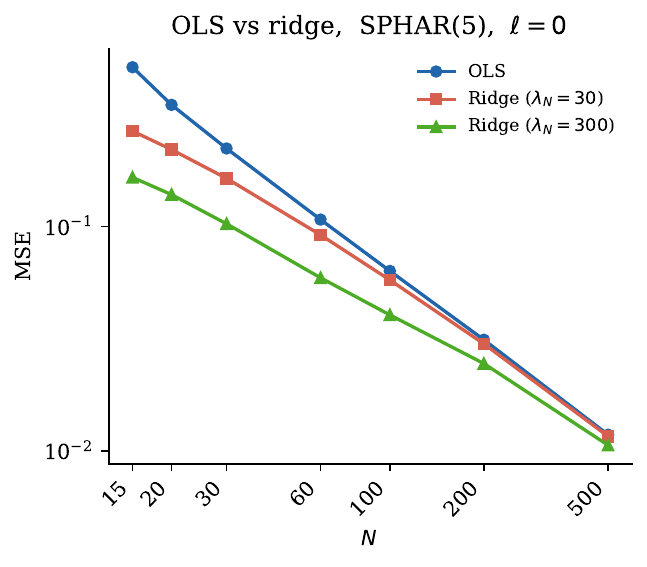}
\caption{Finite-sample comparison of ordinary least squares and ridge
regularization for SPHAR$(5)$ at degree $\ell=0$ ($N_{\mathrm{rep}}=1000$ replications).}
\label{fig:ols_ridge}
\end{figure}

\begin{figure}[htbp]
\centering
\includegraphics[width=0.68\textwidth]{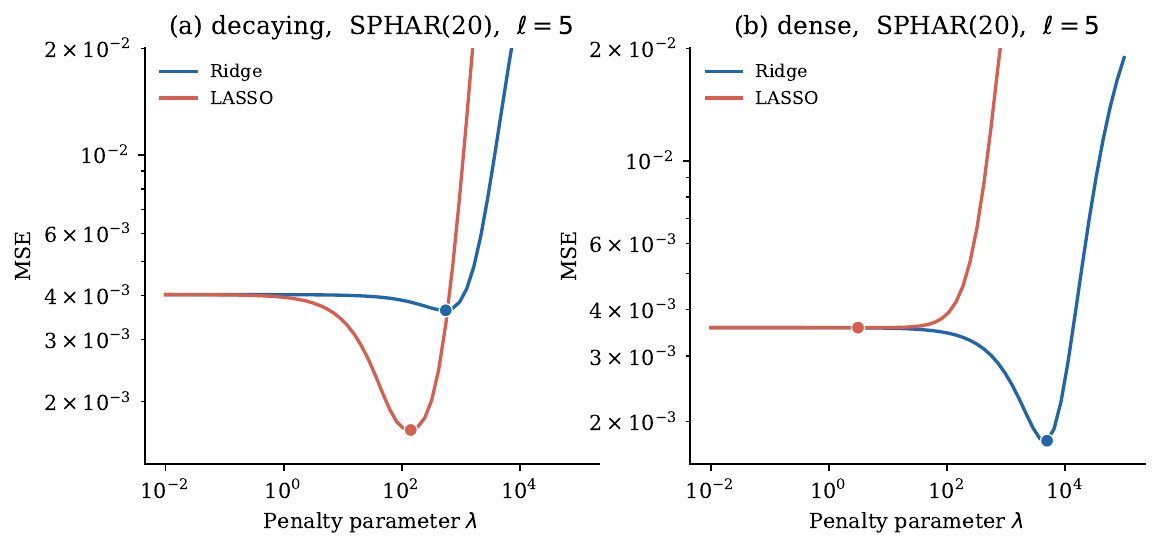}
\caption{Finite-sample comparison of ridge and $\ell^1$-regularization for
SPHAR$(20)$ at degree $\ell=5$, $N=500$ ($N_{\mathrm{rep}}=500$ replications), with decaying coefficients
$0.3e^{-j/2}$ (left) and dense equal coefficients $0.04$ (right). Dots mark each curve's minimum.}
\label{fig:ridge_lasso}
\end{figure}

\paragraph{Comparison with OLS and $\ell^1$ regularization.}
As a complementary check we compare ordinary least squares, ridge and
$\ell^1$-regularization. In Figure~\ref{fig:ols_ridge} (SPHAR$(5)$, $\ell=0$, decaying coefficients
$\boldsymbol\varphi=(0.6,0.2,0.1,0.05,0.02)$) ridge with $\lambda_N=300$ reduces the mean squared error of OLS from
$0.512$ to $0.165$ at $N=15$ and from $0.063$ to $0.040$ at $N=100$; at $N=500$ the gain is small
($0.0118$ against $0.0106$), as expected since the penalty matters less as the effective sample size grows. The coefficients sum to $0.97$, so that this model is close to a unit root ($p_0(1)=0.03$), a setting that favours shrinkage; moreover, $N=15$ and $N=100$ lie below $M_0(5)=200$, where Lemma~\ref{lem:inverse_moment} does not apply.
In Figure~\ref{fig:ridge_lasso} (SPHAR$(20)$, $\ell=5$, $N=500$) each method is evaluated over its own penalty grid; the two penalty
scales are not comparable, so we compare the minimum of each curve (an oracle that uses the truth). With a few dominant lags
(left panel) $\ell^1$ is better, with oracle mean squared error $0.0017$ against $0.0036$ for ridge; with
dense equal coefficients (right panel) ridge is better, $0.0018$ against $0.0036$, the latter being the unpenalized value.
Neither method dominates; the comparison does not address data-driven choice of the penalty.

%------------------------------------------------------------
\subsection{Gaussianity within a degree}
\label{subsec:num_gaussianity}

\begin{figure}[htbp]
\centering
\includegraphics[width=0.95\textwidth]{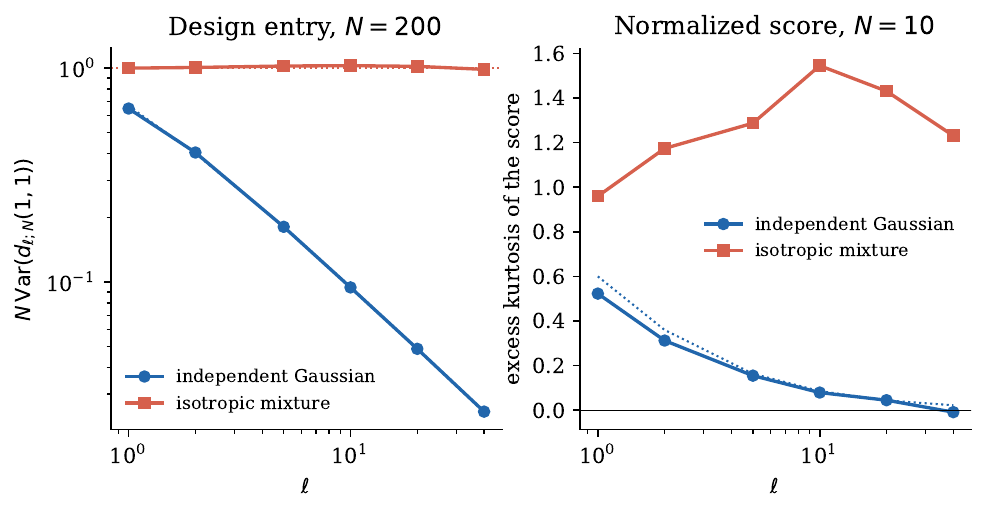}
\caption{Independent Gaussian blocks and isotropic non-Gaussian blocks with the same covariance ($p=1$, $\varphi_{\ell,1}=0$). \emph{Left}: $N\operatorname{Var}(d_{\ell;N}(1,1))$ for $N=200$; dotted lines: $2/(2\ell+1)$ and $1$. \emph{Right}: excess kurtosis of the normalized score for $N=10$; dotted line: $18/(N(2\ell+1))$.}
\label{fig:nongaussian}
\end{figure}

We illustrate the example of Remark~\ref{rem:A1bis}. We take $p=1$, $\varphi_{\ell,1}=0$ and $C_{\ell;Z}=1$, and compare independent Gaussian blocks with the isotropic mixture $\bigl((2\ell+1)W\bigr)^{1/2}u$, with $u$ uniform on the unit sphere of $\mathbb R^{2\ell+1}$ and $W$ Gamma distributed with mean one and variance $v=1$; both have covariance $I_{2\ell+1}$. The left panel of Figure~\ref{fig:nongaussian} reports $N\operatorname{Var}(d_{\ell;N}(1,1))$ for $N=200$ ($4000$ replications): it decays like $2/(2\ell+1)$ for Gaussian blocks, as in Lemma~\ref{lem:ridge_moments}, and stays at $v=1$ for the mixture. The right panel reports the excess kurtosis of the normalized score for $N=10$ ($40000$ replications): for Gaussian blocks it decays like $1/(2\ell+1)$, in line with the value $18/(N(2\ell+1))$ of Remark~\ref{rem:cumulant_exact} (dotted line), whereas for the mixture it does not decay. This example shows that isotropy and uncorrelated harmonic
coefficients alone do not guarantee the improvement in concentration
with the multiplicity $2\ell+1$ obtained under Gaussianity.

\section*{Code and data availability}
The Python script \textit{ridge\_simulations.py} generates all
the figures and tables of Section~\ref{sec:numerical}.
The simulations use the master seed $221981$, from which
replication-specific seeds are derived. No external data are used.
The script is available from the authors on request.

\section*{Funding}
C.~Durastanti and A.~Vidotto acknowledge support from Sapienza
University of Rome through the Bandi di Ateneo programme
(grant RM123188F69A66C1).
C.~Durastanti also acknowledges support from grant RG1241907D2FF327
under the same programme.
A.~Vidotto was additionally supported by the Sapienza research project ``RECLAIM@DES'' (CUP B83C26001140005).
and the GNAMPA 2026 project ``Dinamica di campi aleatori su variet\`a'' (CUP E53C25002010001).
Both authors are members of the Gruppo Nazionale per l'Analisi Matematica,
la Probabilit\`a e le loro Applicazioni (GNAMPA) of the
Istituto Nazionale di Alta Matematica (INdAM).

\section*{Declaration of AI use}
The authors used Claude (Anthropic)
to assist with code development, language editing, and the
critical review and revision of mathematical arguments.
The authors reviewed all AI-assisted contributions and take
full responsibility for the content of the paper.

\bibliographystyle{plain}
\bibliography{biblio}

\end{document}